\documentclass[11pt]{amsart}
\usepackage[top=3cm,bottom=2cm,left=3cm,right=3cm]{geometry}
\usepackage[utf8]{inputenc}
\usepackage[english]{babel}
\usepackage{amsmath,amsthm,amssymb,amscd,amsfonts,amsbsy}
\usepackage{mathtools}
\usepackage{xcolor}
\usepackage{enumitem}
\usepackage{booktabs}
\usepackage{url}
\usepackage{listings}
\newcommand{\pr}{\varpi}

\newcommand{\R}{\ensuremath{\mathbb{R}}}

\newtheorem{theorem}{Theorem}

\newtheorem{proposition}{Proposition}
\newtheorem{corollary}{Corollary}
\newtheorem{lemma}{Lemma}

\newtheorem{remark}{Remark}

\newtheorem {mtheorem} {Theorem}

\DeclareMathOperator{\rk}{rk}
\DeclareMathOperator{\Jac}{Jac}

\usepackage{hyperref}

\title[Characterization of Fold--Fold Centers and New Cyclicity Lower Bounds]
{Poincaré--Lyapunov Characterization of Fold--Fold Centers and New Cyclicity Lower Bounds for Piecewise Polynomial Systems}
\author{Gabriel Fazoli}
\address{Departamento de Matem\'{a}tica - Instituto de Matem\'{a}tica, Estat\'{i}stica e Computa\c{c}\~{a}o Cient\'{i}fica (IMECC) - Universidade
Estadual de Campinas (UNICAMP), \ Rua S\'{e}rgio Buarque de Holanda, 651, Cidade Universit\'{a}ria Zeferino Vaz, 13083-859, Campinas, SP,
Brazil}
\email{gabrielfazoli@gmail.com}

\author{Luiz F. Gouveia}
\address{Departamento de Física, Química e Matemática (DFQM) - Universidade Federal de São Carlos, campus Sorocaba, Rodovia João Leme dos Santos (SP-264), Km 110 - Sorocaba - SP - Brazil}
\email{lgouveia@ufscar.br}

\author{Douglas D. Novaes}
\address{Departamento de Matem\'{a}tica - Instituto de Matem\'{a}tica, Estat\'{i}stica e Computa\c{c}\~{a}o Cient\'{i}fica (IMECC) - Universidade
Estadual de Campinas (UNICAMP), \ Rua S\'{e}rgio Buarque de Holanda, 651, Cidade Universit\'{a}ria Zeferino Vaz, 13083-859, Campinas, SP,
Brazil}
\email{ddnovaes@unicamp.br}

\allowdisplaybreaks
\begin{document}



\begin{abstract}
We study the center and cyclicity problems for monodromic fold--fold
singularities of planar analytic Filippov vector fields, at which both component
fields have an invisible quadratic tangency with the switching line. In the
spirit of the Poincaré--Lyapunov theorem, we prove that such a singularity is a
center if and only if nonconstant analytic first integrals of the two component
fields can be chosen to agree on the switching line. A canonical choice of formal first integrals, computable by a linear recurrence,
yields focus quantities that generate the same ideals as the even Lyapunov
coefficients. This leads to
a rank criterion for the bifurcation of crossing limit cycles. As an
application, we show that at least $15$, $31$ and $51$ small-amplitude crossing
limit cycles bifurcate from fold--fold centers of piecewise polynomial systems of
degrees $2$, $3$ and $4$, respectively, improving the
previously known lower bounds for the local cyclicity of monodromic
singularities of planar piecewise polynomial systems. To the best of our
knowledge, these are the largest numbers of limit cycles known for planar
piecewise polynomial systems of these degrees
with a straight switching line.
\end{abstract}

\maketitle

\section{Introduction}

A classical problem in the qualitative theory of planar polynomial vector fields
is the \emph{local cyclicity problem}: to determine the maximum number $M(n)$ of
small-amplitude limit cycles that can bifurcate from an elementary center or weak
focus under perturbations within the class of polynomial vector fields of
degree~$n$. The study of centers and foci goes back to Poincaré and Lyapunov
\cite{Lyapunov-1892, Poincare-1885-zbMATH02700668}. The usual approach relies on
the \emph{Lyapunov coefficients}, namely the coefficients of the Taylor expansion
of the displacement map near the singular point: they determine the stability of
a weak focus, and the number of them that can be made independent controls how
many limit cycles can be produced by small perturbations. Alternatively, by the
Poincaré--Lyapunov theorem \cite{romanovski-shafer-09-zbMATH05295057}, once the
linear part is brought to the form $(-y,x)$, the singular point is a center if
and only if the system admits a formal first integral of the form
$H(x,y)=x^2+y^2+\cdots$. Solving the first-integral equation order by order, one
finds at each step an obstruction, the \emph{focus quantity}. The focus
quantities are polynomials in the coefficients of the vector field, and their
simultaneous vanishing characterizes the center. Moreover, they coincide with the
Lyapunov coefficients, up to nonzero constant factors, modulo the ideal generated by the preceding ones, so they
can replace them in the study of limit-cycle bifurcations
\cite{romanovski-shafer-09-zbMATH05295057}. This equivalence has an important
practical consequence. The computation of the Lyapunov coefficients requires
integrating the variational equations of the return map order by order, and the
resulting expressions grow quickly in size. The focus quantities, in contrast,
are obtained by a purely algebraic recursion: at each order, one solves a linear
equation for the homogeneous part of $H$, and the focus quantity is the
obstruction to its solvability. They are therefore much better suited to
symbolic computation, and the Poincaré--Lyapunov theorem turns out to be an
effective tool for the local cyclicity problem.

Within this framework, Bautin proved that $M(2)=3$ \cite{Bautin-1952}. For higher
degrees only lower bounds are known. A cubic system with $12$ small-amplitude limit
cycles was found by Yu and Tian \cite{YT14}, with a proof completed in
\cite{Gine-Gouveia-Torregrosa-21-zbMATH07291340}, where a quartic system with $21$ such
cycles is also given. More recently, Torregrosa
exhibited two new families of cubic systems with $12$ such cycles
\cite{Torregrosa-25-zbMATH07971647}. Hence, to date, $M(3)\geq 12$ and
$M(4)\geq 21$.

The local cyclicity problem can also be posed for planar piecewise polynomial vector
fields in the sense of Filippov. Throughout this paper, a Filippov vector field
is a pair $Z=(Z^+,Z^-)$, where $Z^\pm=X^\pm(x,y)\,\partial_x+Y^\pm(x,y)\,\partial_y$ are analytic vector
fields. The vector field $Z$ is defined as
\[
Z(x,y)=
\begin{cases}
Z^+(x,y), & y>0,\\[2pt]
Z^-(x,y), & y<0,
\end{cases}
\]
and its dynamics on the switching line $\Sigma=\{y=0\}$ is defined by the Filippov convention
\cite{Filippov1988,Guardia-Seara-Teixeira-11-zbMATH05860005}. We say that $Z$ is
\emph{polynomial of degree $n$} if $Z^+$ and $Z^-$ are polynomial vector fields
of degree at most $n$. A \emph{crossing periodic orbit} is a periodic orbit that
meets $\Sigma$ only at crossing points, that is, at points where
$Y^+(x,0)\,Y^-(x,0)>0$. An isolated crossing periodic orbit is called a
\emph{crossing limit cycle}. A singular point $p\in\Sigma$ is \emph{monodromic} if the orbits of $Z$ near $p$ turn around it, so that a Poincar\'e return map is defined on a semi-line of $\Sigma$ with endpoint $p$. A monodromic singular point $p\in\Sigma$ is a
\emph{center} if all the orbits in a punctured neighborhood of $p$ are crossing
periodic orbits, that is, if the Poincar\'e return map around $p$ is the
identity.

By analogy with the smooth case, we denote by $M_c(n)$ the maximum number of
small-amplitude crossing limit cycles that can bifurcate from a monodromic
singular point on $\Sigma$ under perturbations within the class of polynomial
Filippov vector fields of degree $n$; the perturbations are not required to
preserve the singular point.
Braun, da Cruz and Torregrosa obtained $12$ small-amplitude crossing limit cycles for
quadratic systems \cite{BRAUN}. Previously claimed bounds of $16$
\cite{daCruz-Novaes-Torregrosa-19} and $13$
\cite{Gouveia-Torregrosa-21-zbMATH07348655} are not valid, as
pointed out in \cite{BRAUN}, so that $12$ is the best lower bound known so far for $M_c(2)$.  Gouveia and Torregrosa, expanding the Lyapunov
coefficients in the perturbation parameters, obtained $26$ for cubic systems
\cite{Gouveia-Torregrosa-21-zbMATH07348655}. Later, exploiting the equivalence
between Lyapunov coefficients and first-order Melnikov functions, they obtained
$43$ for quartic systems \cite{Gouveia-Torregrosa-22-zbMATH07555998}. We stress
that these constructions combine the limit cycles obtained from the Lyapunov
coefficients with a final \emph{pseudo-Hopf bifurcation}: in this bifurcation, a
perturbation creates a sliding segment on $\Sigma$, and an additional crossing
limit cycle surrounding it appears
\cite{MR5077343,Kuznetsov-Rinaldi-Gragnani-03-zbMATH02141912} (see Remark \ref{rem:pseudo-hopf}).

The lower bounds above concern singular points at which both $Z^+$ and $Z^-$
have a focus. However, a monodromic singular point
$p\in\Sigma$ may be of different natures. In the simplest situations, each of
$Z^+$ and $Z^-$ has at $p$ either a monodromic singular point (focus) or an invisible quadratic tangency
with $\Sigma$ (invisible fold). This leads to three types of monodromic
singularities: \emph{focus--focus}, \emph{fold--focus} and \emph{fold--fold}.
Several Lyapunov coefficients of the fold--fold singularity were already
computed by Filippov \cite[Chapter~4]{Filippov1988}. Coll, Gasull and Prohens
\cite{Coll-Gasull-Prohens-01-zbMATH01579972} treated the three types separately
by means of generalized polar coordinates, calling fold points
\emph{parabolic}, and computed the first three Lyapunov coefficients in each
case. Accordingly, we write $M^{\mathrm{focus}}(n)$,
$M^{\mathrm{fold\text{-}focus}}(n)$ and $M^{\mathrm{fold}}(n)$ for the number
$M_c(n)$ restricted to singularities of the corresponding type. Clearly,
$M_c(n)\geq\max\{M^{\mathrm{focus}}(n),M^{\mathrm{fold\text{-}focus}}(n),
M^{\mathrm{fold}}(n)\}$. In this notation, the results above read
$M^{\mathrm{focus}}(2)\geq 12$, $M^{\mathrm{focus}}(3)\geq 26$ and
$M^{\mathrm{focus}}(4)\geq 43$. For the fold--focus type, Zhang and Du proved that at
least ten limit cycles can bifurcate from the singularity in piecewise quadratic systems
\cite{Zhang-Du-23}, that is, $M^{\mathrm{fold\text{-}focus}}(2)\geq 10$.

Among these three types, this paper is devoted to the fold--fold case, which is
genuinely non-smooth. In the focus--focus and fold--focus cases, at least one
component field has a singular point at $p$. At a fold--fold singularity, on the
other hand, neither $Z^+$ nor $Z^-$ vanishes at $p$. The monodromy is created
entirely by the switching line: each half-orbit leaves $\Sigma$ and returns to
it after turning around an invisible fold. 
Taking $p=(0,0)$, our hypotheses read
\begin{equation}\label{eq:contact-multiplicity-2}
    Y^{\pm}(p)=0, \qquad X^{\pm}(p)\,Y_x^{\pm}(p)\neq 0,
\end{equation}
and
\begin{equation}\label{eq:invisible}
    X^+(p)\,Y_x^+(p)<0, \qquad X^-(p)\,Y_x^-(p)>0, \qquad X^+(p)\,X^-(p)<0.
\end{equation}
Indeed, with $\sigma(x,y)=y$, we have $Z^\pm\sigma(p)=Y^\pm(p)=0$ and
$(Z^\pm)^2\sigma(p)=X^\pm(p)\,Y_x^\pm(p)\neq 0$, so $p$ is a fold of both $Z^+$ and
$Z^-$. The first two inequalities in \eqref{eq:invisible} mean that both folds
are invisible. The third one means that $Z^+$ and $Z^-$ turn around $p$ in the
same direction. Together they imply $Y^+(x,0)\,Y^-(x,0)>0$ for small $x\neq 0$,
so that $\Sigma\setminus\{p\}$ is a crossing region near $p$ and $p$ is
monodromic. We assume these conditions throughout and refer to $p$ simply as a
fold--fold singularity.

A different approach, which also covers invisible tangencies of higher even
multiplicity, was developed by Novaes and Silva
\cite{Novaes-Silva-21-zbMATH07391531}. Following the trajectories of $Z^+$ and
$Z^-$, one obtains two half-return maps, each of which takes one of the two
semi-lines of $\Sigma\setminus\{p\}$ into the other. They extend to analytic
involutions $\phi^\pm:(\Sigma,p)\to(\Sigma,p)$, and the Poincaré return map is
the composition $\phi^-\circ\phi^+$, whose isolated fixed points other than $p$
correspond to crossing limit cycles. Writing
\[
    \phi^\pm(x)=-x+\sum_{n\ge2}\phi_n^\pm x^n,\qquad
    \Delta(x):=\delta\big(\phi^+(x)-\phi^-(x)\big)=\sum_{n\ge2}V_nx^n,
\]
where $\delta=\operatorname{sign}X^+(p)$, one obtains the displacement function
$\Delta$ and the \emph{Lyapunov coefficients} $V_n=\delta(\phi_n^+-\phi_n^-)$.
Thus $p$ is a center if and only if $V_n=0$ for all $n\ge 2$; otherwise, the
sign of the first nonvanishing $V_n$ determines its stability. Novaes and Silva
proved that the first nonvanishing Lyapunov coefficient always has even index:
if $V_2=\dots=V_{2\ell}=0$, then $V_{2\ell+1}=0$. Accordingly, their criterion
for the bifurcation of crossing limit cycles is stated in terms of the even
Lyapunov coefficients only. They also provided a recursive formula for the
coefficients of $\phi^\pm$, and constructed a piecewise quadratic family with
five hyperbolic crossing limit cycles bifurcating from a fold--fold singularity
that is preserved by the perturbation. A subsequent pseudo-Hopf bifurcation raises this number to six.
Fan and Du later proved that at least seven small-amplitude crossing limit
cycles can bifurcate from a fold--fold singularity in a class of piecewise
quadratic systems \cite{Fan-Du-22-zbMATH07544583}, that is,
$M^{\mathrm{fold}}(2)\geq 7$.

\subsection*{Main results}
As in the smooth case, computing the half-return maps and the Lyapunov
coefficients to high order is demanding, especially for families with many
parameters. Motivated by the Poincaré--Lyapunov theorem, we characterize centers
through first integrals instead.

\begin{mtheorem}\label{thm:introduction-center}
Let $Z=(Z^+,Z^-)$ be an analytic Filippov vector field satisfying
\eqref{eq:contact-multiplicity-2} and \eqref{eq:invisible} at $p=(0,0)$. Then
the following statements are equivalent:
\begin{enumerate}[label=\textup{(\roman*)}]
\item $p$ is a center;
\item $Z^\pm$ admit formal first integrals $h^\pm$ of the form
\begin{equation}\label{eq:first-integral-form}
    h^\pm(x,y)=x^2\pm c^\pm y
      +\sum_{\substack{i,j\ge0\\i+2j\ge3}}h_{ij}^\pm x^iy^j,
      \qquad c^+,c^->0,
\end{equation}
with $h^\pm_{2r,0}=0$ for every $r\geq2$, such that
$h^+|_{\Sigma}=h^-|_{\Sigma}$;
\item $Z^\pm$ admit analytic first integrals $H^\pm$, defined on a
neighborhood of $p$, of the form \eqref{eq:first-integral-form}, such that
$H^+|_{\Sigma}=H^-|_{\Sigma}$.
\end{enumerate}
\end{mtheorem}

At a fold--fold singularity, the problem has a different nature than in the
smooth case. Since $p$ is a regular point of both $Z^+$ and $Z^-$, each of them
always admits first integrals of both kinds in
Theorem~\ref{thm:introduction-center}: analytic first integrals of the
form~\eqref{eq:first-integral-form} and, among the formal ones, a unique one
satisfying the normalization $h^\pm_{2r,0}=0$ for $r\geq2$ in~(ii), which we
call the \emph{reduced first integral} of $Z^\pm$. Thus the existence of a
first integral is no longer an obstruction. The obstruction lies in the
compatibility of the first integrals of $Z^+$ and $Z^-$ along $\Sigma$.
Theorem~\ref{thm:introduction-center} consists of the equivalences
\ref{item:equiv-center}$\Leftrightarrow$\ref{item:equiv-formal-first-integral}$\Leftrightarrow$\ref{item:equiv-analytic-first-integral}
of Theorem~\ref{thm:center-characterization}, which also characterizes centers
through continuous first integrals of $Z$.

The reduced first integrals are not only unique but also computable: each
coefficient $h^\pm_{ij}$ is a polynomial, with rational coefficients, in
finitely many coefficients of $Z^\pm$ and in $1/X^\pm(p)$ and $1/Y^\pm_x(p)$,
obtained by a recursion that is linear in the unknown coefficients of $h^\pm$
(Lemma~\ref{lem:first-integral-is-polynomial}). In general, $h^\pm$ is only a
formal power series. Since
$h^\pm|_\Sigma=x^2+\sum_{m\geq1}h^\pm_{2m+1,0}\,x^{2m+1}$, we define the
\emph{focus quantities}
\[
    w_{2m+1}=h^+_{2m+1,0}-h^-_{2m+1,0},\qquad m\geq1 .
\]
By Theorem~\ref{thm:introduction-center}, $p$ is a center if and only if
$w_{2m+1}=0$ for all $m\geq1$. As in the smooth case, the focus quantities are
thus obtained by a purely algebraic recursion on the coefficients of $Z^\pm$,
without computing the half-return maps.

The focus quantities play, for the fold--fold singularity, the role that the
classical focus quantities play for the elementary weak focus. Each $w_{2m+1}$
coincides with $-\delta V_{2m}$ modulo the ideal generated by
$V_2,\dots,V_{2m-2}$. In particular,
$\langle w_3,\dots,w_{2m+1}\rangle=\langle V_2,\dots,V_{2m}\rangle
=\langle V_2,\dots,V_{2m+1}\rangle$ for every $m\geq1$, in the ring of
polynomials in the coefficients of $Z^\pm$ localized at
$X^+(p)X^-(p)Y^+_x(p)Y^-_x(p)$
(Proposition~\ref{prop:generate-the-same-ideal} and
Corollary~\ref{cor:ideals}). Thus we recover in a purely algebraic way the fact,
proved in \cite[Theorem~B]{Novaes-Silva-21-zbMATH07391531}, that the first
nonvanishing Lyapunov coefficient has even index. This
relation allows us to state the bifurcation criterion of Novaes and Silva
\cite[Theorem~E]{Novaes-Silva-21-zbMATH07391531} in terms of the focus
quantities, and to obtain lower bounds for $M^{\mathrm{fold}}(n)$ from the ranks
of their Jacobian matrices (Theorem~\ref{thm:bifurcation-1} and
Corollaries~\ref{cor:bifurcation-2} and~\ref{cor:bifurcation-3}). The two corollaries
are the counterparts of known criteria for smooth centers
\cite{Christopher-05-zbMATH05035724,Gine-Gouveia-Torregrosa-21-zbMATH07291340,Gouveia-Torregrosa-21-zbMATH07283589}.

Combining Corollaries~\ref{cor:bifurcation-2} and~\ref{cor:bifurcation-3} with the computation of the focus
quantities of piecewise polynomial families of degrees two, three and four, we
obtain the following result.

\begin{mtheorem}\label{thm:introduction-bounds}
For $n=2,3,4$, there exist polynomial Filippov vector fields of degree $n$ with
a fold--fold center at the origin from which at least $14$, $30$ and $50$
small-amplitude crossing limit cycles, respectively, bifurcate under
perturbations within the class of polynomial Filippov vector fields of degree
$n$ that preserve the fold--fold singularity. Allowing, in addition, a
perturbation of the same degree that separates the two folds, a pseudo-Hopf
bifurcation produces one further crossing limit cycle. Consequently,
\[
    M^{\mathrm{fold}}(2)\geq 15,\qquad
    M^{\mathrm{fold}}(3)\geq 31,\qquad
    M^{\mathrm{fold}}(4)\geq 51.
\]
\end{mtheorem}

The constructions are given in Section~\ref{subsection:new-bounds}. Consequently, $M_c(2)\geq 15$,
$M_c(3)\geq 31$ and $M_c(4)\geq 51$, improving the previously known lower bounds
(see Table~\ref{tab:bounds}). To the best of our knowledge, these values also exceed
the known lower bounds for the total number of crossing limit cycles, not necessarily small
or in a single nest, of piecewise polynomial systems of these degrees with a straight
switching line; see \cite{Ascoli-Novaes-26} for the growth of this number with $n$.

\begin{table}[ht]
\centering
\caption{Lower bounds for $M_c(n)$.}
\label{tab:bounds}
\begin{tabular}{@{}c c c@{}}
\toprule
$n$ & Previous bound & Theorem~\ref{thm:introduction-bounds}\\
\midrule
$2$ & $12$ \cite{BRAUN} & $15$\\
$3$ & $26$ \cite{Gouveia-Torregrosa-21-zbMATH07348655} & $31$\\
$4$ & $43$ \cite{Gouveia-Torregrosa-22-zbMATH07555998} & $51$\\
\bottomrule
\end{tabular}
\end{table}

\subsection*{Structure of the paper} In Section~\ref{sec:reduced}, we
study germs of involutions and their associated folds, introduce the reduced fold
of an involution (Lemma~\ref{lem:reduced-fold}) and the reduced first integral of
a vector field with a fold (Lemma~\ref{lem:first-integral-is-polynomial}), and
prove the characterization of fold--fold centers
(Theorem~\ref{thm:center-characterization}). We then define the focus quantities
and relate them to the Lyapunov coefficients
(Proposition~\ref{prop:generate-the-same-ideal} and
Corollary~\ref{cor:ideals}). In Section~\ref{sec:lower-bounds}, we state the
bifurcation criteria in terms of the focus quantities
(Theorem~\ref{thm:bifurcation-1} and Corollaries~\ref{cor:bifurcation-2}
and~\ref{cor:bifurcation-3}), describe the algorithm used to verify them,
including an optional reduction modulo a prime, and present the families of
degrees $2$, $3$ and $4$ that prove Theorem~\ref{thm:introduction-bounds}
(Section~\ref{subsection:new-bounds}).

\section{Reduced first integrals and focus quantities}\label{sec:reduced}

    \subsection{Involutions and reduced folds}
    We start by considering germs of folds and involutions in one variable. We work simultaneously in the analytic and formal categories. We also omit the domains and targets of maps whenever no confusion can arise. For a general discussion of the relation between folds and their associated involutions, see \cite{Mancini-Manoel-Teixeira-zbMATH02177455}.
    
    Recall that a \emph{fold} is a germ of a function $f:(\R,p) \rightarrow (\R, f(p))$ such that $f'(p)=0$ and $f''(p)\neq 0$, while an \emph{involution} is a germ of a diffeomorphism $\phi:(\R,p) \rightarrow (\R,p)$ such that $\phi \circ \phi = \mathrm{id}$; it is \emph{nontrivial} if $\phi\neq\mathrm{id}$. We say that a fold $f$ and an involution $\phi$ are \emph{associated} if $f\circ \phi = f$. The same definitions apply in the formal category, with germs replaced by formal power series.

    Every fold has a unique associated nontrivial involution, which is analytic if the fold is analytic. Conversely, every nontrivial involution $\phi$ has associated folds, for instance $(x-\phi(x))^2$, but not a unique one: if $f$ is associated with $\phi$, so is $\psi\circ f$ for every germ of diffeomorphism $\psi$; and any two folds $f$ and $g$ associated with the same involution satisfy $f=\psi\circ g$ for some germ of diffeomorphism $\psi$. After fixing a coordinate, this non-uniqueness is removed by the normalization in the following lemma.
    
    \begin{lemma}\label{lem:reduced-fold}
    Let $\phi:(\R,0)\rightarrow(\R,0)$ be a nontrivial formal involution. Then, there exists a unique formal fold associated with $\phi$ of the form
        \begin{equation}\label{eq:reduced-fold-formal}
        f(x)=x^2+\sum_{i\geq1}a_{2i+1}x^{2i+1}.
        \end{equation}
    \end{lemma}

    \begin{proof}
        Since $\phi$ is an involution, $\phi'(0)^2=1$; if $\phi'(0)=1$ and $\phi(x)=x+cx^r+\mathcal O(x^{r+1})$ with $c\neq0$, then $\phi\circ\phi(x)=x+2cx^r+\mathcal O(x^{r+1})$, which is impossible. Hence $\phi'(0)=-1$, so $f(x)=(x-\phi(x))^2=4x^2+\mathcal O(x^3)$ is a formal fold associated with $\phi$. The idea is to start with this $f$, to construct a sequence $f_k$ of formal folds with the property of \eqref{eq:reduced-fold-formal} up to order $2k+1$, and take its limit. For $k=1$, we take $f_1 = 2(f-f(0))/f''(0)$. Suppose we have constructed $f_k$, that is,
        \[
            f_k(x) = x^2 + \sum_{i=1}^{k} a_{2i+1}x^{2i+1} + \mathcal{O}(x^{2k+2}).
        \]
        Let $a_{2k+2}$ be the coefficient of $x^{2k+2}$ in $f_k$, and take the diffeomorphism
        \[
            \psi(t)=t-a_{2k+2}t^{k+1}
        \]
        and set $f_{k+1}=\psi\circ f_k$. Then $f_{k+1}$ is still a fold and satisfies \eqref{eq:reduced-fold-formal} up to order $2k+3$. Since, at each step, $j^{2k+1}f_{k+1} = j^{2k+1}f_k$, the sequence $\{f_k\}$ converges to a formal fold $f$ satisfying \eqref{eq:reduced-fold-formal}. For uniqueness, let $f$ and $g$ be two formal folds satisfying \eqref{eq:reduced-fold-formal}. Since they are associated with the same involution, $f=\psi\circ g$ for some local diffeomorphism $\psi$, and comparing the coefficients of $x^2$ gives $\psi(t)=t+\mathcal O(t^2)$. If $\psi\neq\mathrm{id}$, write $\psi(t)=t+ct^r+\mathcal O(t^{r+1})$ with $c\neq0$ and $r\geq2$; then $f-g=c\,x^{2r}+\mathcal O(x^{2r+1})$, which contradicts the fact that $f-g$ has only odd-degree terms. Hence $\psi=\mathrm{id}$ and $f=g$.
    \end{proof}

    We call a fold as in \eqref{eq:reduced-fold-formal} a \emph{reduced fold}. Hence, Lemma~\ref{lem:reduced-fold} gives a bijective correspondence between reduced formal folds and nontrivial formal involutions. The coefficients of each of them determine the coefficients of the other. 

    \begin{proposition}\label{prop:polynomial-functions}
        For every $m\ge 2$, there exist polynomials $P_m,Q_m\in \mathbb{Q}[X_1,\ldots,X_{m-1}]$ such that, for every reduced fold $f(x) = x^2 + \sum_{i\ge 1} a_{2i+1} x^{2i+1}$, the nontrivial involution $\phi(x) = -x + \sum_{i\ge 2} \phi_i x^i$ associated with $f$ is given by
        \begin{align*}
            \phi_2 & = -a_3, \\ 
            \phi_{2m-1} & = P_m(a_3,\ldots,a_{2m-1}), \\
            \phi_{2m} & = - a_{2m+1} + Q_m(a_3,\ldots,a_{2m-1}).
        \end{align*}
        Moreover, the polynomials $P_m,Q_m$ are effectively determined by the jets of the equation $f\circ \phi = f$. 
    \end{proposition}
    \begin{proof}
    Write $f(\phi(x))-f(x)=\sum_{k\geq3}E_k x^k$. For every $k\geq3$, the coefficient of $x^k$ in $\phi(x)^2$ is $-2\phi_{k-1}+\sum_{j=2}^{k-2}\phi_j\phi_{k-j}$. Moreover, since $\phi(x)=-x+\mathcal O(x^2)$, for $3\leq j\leq k$ the coefficient of $x^k$ in $\phi(x)^j$ is a polynomial with integer coefficients in the $\phi_i$ with $2\leq i\leq k-j+1\leq k-2$. Hence $E_k$ depends on $\phi_{k-1}$ only through the term $-2\phi_{k-1}$, and otherwise only on $\phi_2,\ldots,\phi_{k-2}$ and on $a_j$ with $j\leq k$. We now solve the equations $E_k=0$ by induction on $k$. The case $k=3$ gives $\phi_2=-a_3$. For $k=2m$ with $m\geq2$, $E_{2m}=0$ gives $\phi_{2m-1}=P_m(a_3,\ldots,a_{2m-1})$. For $k=2m+1$ with $m\geq2$, the only contribution of $a_{2m+1}$ is $a_{2m+1}((-1)^{2m+1}-1)=-2a_{2m+1}$, so $E_{2m+1}=0$ gives $\phi_{2m}=-a_{2m+1}+Q_m(a_3,\ldots,a_{2m-1})$. The only division is by $2$, so $P_m$ and $Q_m$ have rational coefficients.
    \end{proof}

    \subsection{Reduced first integral}\label{subsec:reduced-first-integral}

    Let $Z=X\partial_x+Y\partial_y$ be an analytic vector field with contact of multiplicity $2$ with $\Sigma=\{y=0\}$ at $p=(0,0)$, that is, $Y(p)=0$ and $X(p)\,Y_x(p)\neq0$. Since $Z(p)\neq0$, there is an analytic first integral $H$ of $Z$ near $p$ with $dH(p)\neq0$, and every formal first integral of $Z$ at $p$ is of the form $F\circ H$ for some formal power series $F$ in one variable. The \emph{half-return map} $\phi:(\Sigma,p)\to(\Sigma,p)$ assigns to $(x,0)$ the other intersection point with $\Sigma$ of the local orbit of $Z$ through $(x,0)$. As shown below, $H|_\Sigma$ is an analytic fold, and $\phi$ is its nontrivial associated involution; in particular, $\phi$ extends to an analytic involution. Consequently, every germ of an analytic or formal first integral $h=F\circ H$ at $p$ satisfies
    \[
    h|_{\Sigma} \circ \phi = h|_{\Sigma}.
    \]
    If $dh(p)\neq0$, then $h|_{\Sigma}$ is a fold associated with $\phi$. Indeed, write $X(x,y) = \sum a_{ij}x^iy^j$, $Y(x,y) = \sum b_{ij} x^iy^j$, and $h(x,y) = \sum h_{ij}x^iy^j$. Comparing the coefficients of $1$ and $x$ in $Z(h)=0$, we obtain
    \[
        h_{10}=0,\qquad h_{20}=-\frac{b_{10}}{2a_{00}}\,h_{01}\neq0.
    \]
    After imposing $h_{00}=0$ and $h_{20}=1$, we obtain that
    \[
        h(x,y)=x^2-\frac{2a_{00}}{b_{10}}y +\sum_{i+2j\ge 3} h_{ij}x^iy^j.
    \]
    This expansion suggests that, to compute $h$ from the expression $Z(h)=0$, we may assign weights $1$ and $2$ to $x$ and $y$, respectively. 
    
    We say that a formal first integral $h$ is \emph{reduced} if $h|_{\Sigma}$ is a reduced fold.
    
    \begin{lemma}\label{lem:first-integral-is-polynomial}
        With the notation above, $Z$ admits a unique reduced formal first integral $h$, which is algebraically computable from the coefficients of $Z$. More precisely, write $Z = X \partial_x + Y \partial_y$ with $X(x,y) = \sum a_{ij}x^iy^j$ and $Y(x,y) = \sum b_{ij} x^iy^j$. For every $m,n\ge 0$, there exists a polynomial $P_{mn}$ in finitely many variables, with rational coefficients whose denominators are products of positive integers not exceeding $m+2n$, such that
        \[
        h_{mn} = P_{mn}(1/a_{00},1/b_{10}, \{a_{ij},b_{ij}\mid i+2j\le m+2n-1 \})
        \]
        and $h = \sum h_{mn} x^my^n$. Moreover, $P_{mn}$ can be effectively calculated and does not depend on $Z$. 
    \end{lemma}
    \begin{proof}
    Comparing the coefficients of $x^my^n$ in $Z(h)=0$, we obtain
    \begin{multline}\label{eq:recurrence}
        (m+1)a_{00}h_{m+1,n}+(n+1)b_{10}h_{m-1,n+1}
        =-\sum_{\substack{0\leq i\leq m,\;0\leq j\leq n\\
                         (i,j)\neq(0,0)}}
            (m-i+1)a_{ij}h_{m-i+1,n-j}\\
        -\sum_{\substack{0\leq i\leq m,\;0\leq j\leq n\\
                        (i,j)\neq(1,0)}}
            (n-j+1)b_{ij}h_{m-i,n-j+1},
    \end{multline}
    with the convention that $h_{-1,n+1}=0$. Together with
    $h_{00}=0$, $h_{20}=1$, and $h_{2r,0}=0$ for $r\geq2$,
    these equations determine the coefficients recursively.

    Indeed, assign weights $1$ and $2$ to $x$ and $y$, respectively.
    The coefficients of $h$ on the left-hand side of
    \eqref{eq:recurrence} have weight $d=m+1+2n$, whereas those
    on the right-hand side have weight at most $d-1$, since
    $b_{00}=0$. We therefore solve the equations one weight at a time.
    The equations for $d=1$ and $d=2$ give $h_{10}=0$ and
    $h_{01}=-2a_{00}/b_{10}$, respectively.

    If $d$ is odd, we start with $m=0$ and $n=(d-1)/2$.
    The second term on the left-hand side vanishes, so this equation
    determines $h_{1,(d-1)/2}$. Increasing $m$ by two and decreasing
    $n$ by one at each step then determines the remaining coefficients,
    ending with $h_{d,0}$. If $d$ is even and $d\geq4$, we start
    with the prescribed value $h_{d,0}=0$. The equation for $m=d-1$
    and $n=0$ determines $h_{d-2,1}$. Decreasing $m$ by two and
    increasing $n$ by one at each step then determines
    $h_{d-4,2},\ldots,h_{0,d/2}$.

    This determines all the coefficients of $h$ and proves existence
    and uniqueness. The only divisions by coefficients of the vector
    field are by $a_{00}$ and $b_{10}$, and the only other divisors are
    the integers $m+1$ and $n+1$ in \eqref{eq:recurrence}, which do not
    exceed $d$. Moreover, the field coefficients
    appearing in the equations for weight $d$ satisfy $i+2j\leq d-1$.
    Thus induction on $d$ gives the asserted polynomial dependence
    for each coefficient $h_{kl}$, whose weight is $k+2l$.
\end{proof}

    \begin{theorem}\label{thm:center-characterization}
        Let $Z = (Z^+,Z^-)$ be an analytic Filippov vector field with a fold--fold singularity $p\in \Sigma$. Let $h^{\pm}$ be the reduced formal first integrals of $Z^{\pm}$, respectively. Then, the following conditions are equivalent:
        \begin{enumerate}[label=\textup{(\roman*)}]
            \item\label{item:equiv-center} $p$ is a center.
            \item\label{item:equiv-formal-first-integral} $h^+|_{\Sigma} = h^-|_{\Sigma}$.
            \item\label{item:equiv-analytic-first-integral} $Z^\pm$ admit analytic first integrals $H^\pm$, on a neighborhood of $p$, of the form
            \begin{equation}\label{eq:analytic-first-integral-Filippov}
                H^\pm(x,y)=x^2\pm c^\pm y +\sum_{\substack{i,j\ge0\\i+2j\ge3}}H_{ij}^\pm x^iy^j,\qquad c^\pm=\mp\frac{2X^\pm(p)}{Y^\pm_x(p)}>0,
            \end{equation}
            such that $H^+|_{\Sigma}=H^-|_{\Sigma}$.
            \item\label{item:equiv-continuous-first-integral} $Z$ admits a nonconstant continuous first integral $H$ near $p$ \textup{(}that is, $H$ is constant along the crossing orbits of $Z$\textup{)} whose restrictions to the two sides of $\Sigma$ extend analytically to a neighborhood of $p$.
        \end{enumerate} 
    \end{theorem}
    \begin{proof}
        By Lemma \ref{lem:first-integral-is-polynomial}, there exist unique reduced formal first integrals $h^{\pm}$, and their restrictions $h^{\pm}|_{\Sigma}$ are formal folds associated with the half-return maps $\phi^{\pm}$. Since $\phi^-$ is an involution, $p$ is a center if and only if $\phi^-\circ\phi^+=\mathrm{id}$, that is, $\phi^+=\phi^-$; as these are analytic germs, this is equivalent to the equality of their formal expansions. By Lemma~\ref{lem:reduced-fold} and the uniqueness of the nontrivial involution associated with a fold, $\phi^+=\phi^-$ if and only if $h^+|_\Sigma=h^-|_\Sigma$. Hence \ref{item:equiv-center} and \ref{item:equiv-formal-first-integral} are equivalent. 

        Suppose \ref{item:equiv-center} holds, so that $\phi^+=\phi^-=:\phi$. Since $p$ is a regular point of $Z^\pm$, there are analytic first integrals $\hat H^{\pm}$ of $Z^\pm$ with $d\hat H^\pm(p)\neq0$. By the computation in Section~\ref{subsec:reduced-first-integral}, $\hat H^\pm|_{\Sigma}$ are analytic folds associated with $\phi$. Let $f=2\,(\hat H^+|_\Sigma-\hat H^+(p))/(\hat H^+|_\Sigma)''(0)$, so that $f$ is an analytic fold associated with $\phi$ with $f(0)=0$ and $f''(0)=2$. Since $f$ and $\hat H^\pm|_\Sigma$ are associated with the same involution, there are analytic local diffeomorphisms $\psi^{\pm}$ with $\psi^{\pm}\circ \hat H^{\pm}|_{\Sigma}=f$. Then $H^\pm:=\psi^\pm\circ \hat H^\pm$ are analytic first integrals of $Z^\pm$ with $H^+|_\Sigma=H^-|_\Sigma=f=x^2+\mathcal O(x^3)$; that is, $H^\pm_{00}=H^\pm_{10}=0$ and $H^\pm_{20}=1$. From $Z^{\pm}(H^{\pm})=0$ and the computation in Section~\ref{subsec:reduced-first-integral}, we obtain that $H^\pm$ has the form \eqref{eq:analytic-first-integral-Filippov} with
        \[
        c^{\pm} = \mp \frac{2X^{\pm}(p)}{Y^{\pm}_x(p)} >0,
        \]
        giving \ref{item:equiv-analytic-first-integral}. The analytic first integrals in \ref{item:equiv-analytic-first-integral} can be concatenated along $\Sigma$ to give the first integral in \ref{item:equiv-continuous-first-integral}. Finally, suppose \ref{item:equiv-continuous-first-integral} holds, and let $\tilde H^\pm$ be the analytic extensions of the restrictions of $H$ to $\{\pm y\geq0\}$. Since $Z^\pm\tilde H^\pm=0$ on $\{\pm y>0\}$, we have $Z^\pm\tilde H^\pm=0$ near $p$, so $\tilde H^\pm=F^\pm\circ\hat H^\pm$ for some analytic germ $F^\pm$. The function $g=H|_\Sigma=F^\pm\circ(\hat H^\pm|_\Sigma)$ is nonconstant: otherwise, since $\hat H^\pm|_\Sigma$ is a fold, $F^\pm$ would be constant on an interval with endpoint $\hat H^\pm(p)$, hence constant, and $H$ would be constant near $p$. Thus the half-return maps preserve the same nonconstant analytic function $g$. Since $g'$ has no zeros on either sufficiently small punctured semi-line, $g$ is injective on each of them. Both involutions interchange the semi-lines, so $g\circ\phi^+=g\circ\phi^-$ implies $\phi^+=\phi^-$. Thus, $p$ is a center.
    \end{proof}
    
    \subsection{Focus quantities} 
    Let $Z = (Z^+,Z^-)$ be an analytic Filippov vector field with a fold--fold singularity $p\in \Sigma$. Let  
    \[
        h^{\pm}(x,y) = \sum_{i,j\ge 0} h_{ij}^{\pm} x^i y^j, \quad h_{ij}^{\pm}\in \R,
    \]
    be the respective reduced formal first integrals of $Z^{\pm}$. We define the \emph{focus quantities}
    \begin{equation}\label{eq:focus-quantities}
            w_i = h_{i0}^+ - h_{i0}^-
    \end{equation}
    \textup{(}cf.~Theorem~\ref{thm:introduction-center}\textup{)}. Since $h^{\pm}$ are reduced, $w_1=0$ and $w_{2i}=0$ for all $i\ge 1$. 
    
    Let $\phi^\pm(x)=-x+\sum_{i\geq2}\phi^\pm_i x^i$ be the half-return maps of $Z^\pm$ and set $v_i=\phi^+_i-\phi^-_i$. Since $V_i=\delta(\phi^+_i-\phi^-_i)$ and $\delta=\operatorname{sign}X^+(p)\in\{-1,1\}$, we have $V_i=\delta v_i$, equivalently $v_i=\delta V_i$, where $V_i$ are the Lyapunov coefficients of \cite{Novaes-Silva-21-zbMATH07391531}. By Lemma~\ref{lem:first-integral-is-polynomial} and Proposition~\ref{prop:polynomial-functions}, the quantities $h^\pm_{ij}$, $w_i$ and $v_i$ are polynomials in the coefficients of $Z^\pm$ and in $1/a^\pm_{00}$, $1/b^\pm_{10}$. The next proposition shows that the $v_{2m}$ and the $w_{2m+1}$ are related by a triangular change of generators.

\begin{proposition}\label{prop:generate-the-same-ideal}
For every $m\ge 1$, there exists an $m\times m$ lower triangular matrix $M$, with $M_{ii}=-1$ for $1\le i\le m$ and, for $1\le j<i$, $M_{ij}$ given by a polynomial in $2(i-1)$ variables evaluated at $h_{3,0}^+,\ldots,h_{2i-1,0}^+,h_{3,0}^-, \ldots,h_{2i-1,0}^-$, 
such that
    \[
    \left(\begin{array}{c} v_2 \\
    \vdots \\
    v_{2m}\end{array}\right) = M\cdot \left(\begin{array}{c} w_3 \\
    \vdots \\
    w_{2m+1}\end{array}\right). 
    \]
\end{proposition}

\begin{proof}
    We start with the following observation: for any polynomial $F$ in $r$ variables and two tuples of indeterminates $A=(A_1,\ldots,A_r)$ and $B=(B_1,\ldots,B_r)$, we write
    \[
        F(A)-F(B) = \sum_{i=1}^r \frac{F(B_1,\ldots,B_{i-1},A_i,\ldots,A_r)-F(B_1,\ldots,B_i,A_{i+1},\ldots,A_r)}{A_i-B_i}\cdot (A_i-B_i),
    \]
    and since the denominator $A_i-B_i$ divides the respective numerator, the quotient defines a polynomial $F_i$ in $2r$ variables such that
    \[
    F(A)-F(B) = \sum_{i=1}^r F_i(A,B)\cdot (A_i-B_i).
    \]
    Applying this observation to the polynomials $Q_m$ obtained in Proposition \ref{prop:polynomial-functions}, it follows that
    \[
    v_{2m} = -w_{2m+1} +\sum_{j=1}^{m-1} R_{mj}(h_{3,0}^+,\ldots,h_{2m-1,0}^+,h_{3,0}^-, \ldots,h_{2m-1,0}^-) w_{2j+1}
    \]
    for $m\ge2$ and suitable polynomials $R_{mj}$; for $m=1$, we have $v_2=-w_3$. Define $M_{ii}=-1$, $M_{ij}=0$ for $j>i$, and
    \[
    M_{ij} = R_{ij}(h_{3,0}^+,\ldots,h_{2i-1,0}^+,h_{3,0}^-,\ldots,h_{2i-1,0}^-),\qquad j<i.
    \]
    The result follows.
\end{proof}

\begin{corollary}\label{cor:ideals}
Let $\mathcal R$ be the ring of polynomials in the coefficients $a^\pm_{ij},b^\pm_{ij}$ localized at the product $a^+_{00}a^-_{00}b^+_{10}b^-_{10}$. For every $m\geq1$, in $\mathcal R$ we have
\[
\langle w_3,\ldots,w_{2m+1}\rangle=\langle v_2,\ldots,v_{2m}\rangle=\langle v_2,v_3,\ldots,v_{2m+1}\rangle .
\]
In particular, if $v_2=\cdots=v_{2m}=0$, then $v_{2m+1}=0$, so the first nonvanishing Lyapunov coefficient has even index \textup{(}cf.~\cite[Theorem~B]{Novaes-Silva-21-zbMATH07391531}\textup{)}.
\end{corollary}
\begin{proof}
The first equality follows from Proposition~\ref{prop:generate-the-same-ideal}, since $M$ is invertible over $\mathcal R$ \textup{(}$\det M=(-1)^m$\textup{)}. For the second one, let $1\leq k\leq m$. Proposition~\ref{prop:polynomial-functions} gives
\[
v_{2k+1}=P_{k+1}(h^+_{3,0},\ldots,h^+_{2k+1,0})-P_{k+1}(h^-_{3,0},\ldots,h^-_{2k+1,0}),
\]
and the identity for $F(A)-F(B)$ in the proof of Proposition~\ref{prop:generate-the-same-ideal} shows that this difference belongs to $\langle w_3,\ldots,w_{2k+1}\rangle\subset\langle w_3,\ldots,w_{2m+1}\rangle=\langle v_2,\ldots,v_{2m}\rangle$.
\end{proof}

\section{Lower bounds for cyclicity}\label{sec:lower-bounds}

In this section, we use the focus quantities defined in \eqref{eq:focus-quantities} to give a criterion for the bifurcation of crossing limit cycles from a fold--fold singularity. The criterion uses the rank of the Jacobian of the focus quantities with respect to the parameters of a family of Filippov vector
fields. Related rank conditions involving Lyapunov coefficients have been used to study bifurcations from smooth centers \cite{Christopher-05-zbMATH05035724} and in piecewise polynomial and Filippov systems
\cite{Gouveia-Torregrosa-22-zbMATH07555998,Novaes-Silva-21-zbMATH07391531}.
We then describe an algorithm for computing the focus quantities
and checking the rank condition, and apply it to obtain lower
bounds for cyclicity.
\subsection{Bifurcation criterion}

Let $U\subset \R^d$ be a domain. For each $\theta \in U$, consider a Filippov vector field $Z_{\theta} = (Z^+_{\theta},Z^-_{\theta})$. We set
\[
Z^{\pm}_{\theta} = \left(\sum_{i,j\ge 0} a^{\pm}_{ij}(\theta)x^iy^j\right) \partial_x + \left(\sum_{i,j\ge 0} b_{ij}^{\pm}(\theta)x^iy^j\right) \partial_y.
\]
We say that $Z_{\theta}$ is an \emph{analytic family} of Filippov vector fields if its component functions are jointly analytic in $(x,y,\theta)$ near $\{p\}\times U$. In particular, each coefficient $a^{\pm}_{ij}(\theta), b^{\pm}_{ij}(\theta)$ is analytic in $\theta$. When every $Z_{\theta}$ has a fold--fold singularity at $p\in \Sigma$, let $h^{\pm}(\theta) = \sum h_{ij}^{\pm}(\theta) x^i y^j$ be the respective reduced formal first integrals and $w_i(\theta)$ the focus quantities. By Lemma~\ref{lem:first-integral-is-polynomial}, each $h^\pm_{ij}(\theta)$ is a polynomial in finitely many coefficients $a^\pm_{kl}(\theta),b^\pm_{kl}(\theta)$ and in $1/a^\pm_{00}(\theta)$, $1/b^\pm_{10}(\theta)$, which do not vanish on $U$. Hence $h^\pm_{ij}(\theta)$, $w_i(\theta)=h^+_{i0}(\theta)-h^-_{i0}(\theta)$ and, by Proposition~\ref{prop:polynomial-functions}, $v_i(\theta)$ are analytic in $\theta$.

For $k\geq1$, we write $\mathcal W_k=(w_3,w_5,\ldots,w_{2k+1})$, and $\mathcal W_0$ denotes the empty list. We say that a fold--fold singularity $p$ of $Z_{\theta}$ satisfying $w_3=\cdots=w_{2n+1}=0$ and $w_{2n+3}\neq0$ is a \emph{weak focus of order $n+1$}. We say that the \emph{cyclicity of $p$ at $\theta_0$ \textup{(}within the family $Z_\theta$\textup{)} is at least $n$} if, for every neighborhood $D$ of $p$ and every neighborhood $U'$ of $\theta_0$, there exists $\theta\in U'$ such that $Z_\theta$ has at least $n$ crossing limit cycles contained in $D$.

\begin{theorem}\label{thm:bifurcation-1}
    Let $U\subset \R^d$ be a domain, and let $Z_{\theta} = (Z^+_{\theta},Z^-_{\theta})$ be an analytic family of Filippov vector fields with a fold--fold singularity at the same point $p\in \Sigma$ for every $\theta\in U$. Suppose that there exist $\theta_0\in U$ and an integer $n$ with $1\le n\le d$ such that
    \begin{itemize}
        \item $w_{2i+1}(\theta_0)=0$ for $1\le i \le n$;
        \item $\rk \Jac_{\theta}(w_3,\ldots,w_{2n+1})(\theta_0) = n$; and
        \item $w_{2n+3}(\theta_0)\neq 0$.
    \end{itemize}
    Then, for every neighborhood $D$ of $p$ and every neighborhood $U'\subset U$ of $\theta_0$, there exists a nonempty open subset $U_0\subset U'$ such that $Z_{\theta}$ has $n$ distinct hyperbolic crossing limit cycles contained in $D$ for every $\theta \in U_0$. In particular, the cyclicity of $p$ at $\theta_0$ is at least $n$.
\end{theorem}
\begin{proof}
    Set
    \[
    \mathcal V_n(\theta) = \left(\begin{array}{c} v_2(\theta) \\
    \vdots \\
    v_{2n}(\theta)\end{array}\right), \quad \mathcal W_n(\theta) = \left(\begin{array}{c} w_3(\theta) \\
    \vdots \\
    w_{2n+1}(\theta)\end{array}\right).
    \]
    By Proposition \ref{prop:generate-the-same-ideal},
    \[
    \mathcal V_{n}(\theta) = M(\theta) \cdot \mathcal W_n(\theta),
    \]
    where $M(\theta)$ is a lower triangular matrix with $M(\theta)_{ii}=-1$. Differentiating with respect to $\theta$ and using $\mathcal W_n(\theta_0)=0$, we obtain
    \[
    \Jac_{\theta}(v_2,\ldots,v_{2n})(\theta_0) = M(\theta_0)\cdot \Jac_{\theta}(w_3,\ldots,w_{2n+1})(\theta_0).
    \]
    Since $M(\theta_0)$ is invertible, it follows that
    \[
    \rk \Jac_{\theta}(v_2,\ldots,v_{2n})(\theta_0) = \rk \Jac_{\theta}(w_3,\ldots,w_{2n+1})(\theta_0).
    \]
    Moreover, Proposition \ref{prop:generate-the-same-ideal} gives $v_{2n+2}(\theta_0)=-w_{2n+3}(\theta_0)\neq0$. Choose $n$ parameter coordinates corresponding to a nonzero $n\times n$ minor of the Jacobian above and fix the remaining coordinates at their values at $\theta_0$. Applying \cite[Theorem E]{Novaes-Silva-21-zbMATH07391531} to this $n$-parameter family yields an open set of parameters, accumulating at $\theta_0$, for which $Z_\theta$ has $n$ hyperbolic limit cycles; moreover, these cycles converge to $p$ as the parameters tend to $\theta_0$. Hence they are contained in the interior of $D$ for parameters in $U'$ sufficiently close to $\theta_0$, and they are crossing limit cycles, since they cross $\Sigma$ transversally away from $p$. Their hyperbolicity ensures that they persist for all $\theta$ in a nonempty open subset $U_0\subset U'$ of the full parameter space, which proves the conclusion.
\end{proof}

\begin{corollary}\label{cor:bifurcation-2}
    With the notation above, suppose that there exist $\theta_0 \in U$ and an integer $n$ with $1\le n \le d-1$ such that
    \begin{itemize}
        \item $w_{2i+1}(\theta_0)=0$ for $1\le i \le n$ (in particular, $p$ may be a center for $Z_{\theta_0}$); and
        \item $\rk \Jac_{\theta}(w_3,\ldots,w_{2n+3})(\theta_0)=n+1$.
    \end{itemize}
    Then the cyclicity of $p$ at $\theta_0$ is at least $n$.
\end{corollary}
\begin{proof}
    Set $\mathcal W_{n+1}(\theta)=(w_3(\theta),w_5(\theta),\ldots,w_{2n+3}(\theta))$. The rank hypothesis implies that the first $n$ rows of $\Jac_{\theta}\mathcal W_{n+1}(\theta_0)$ are independent. If $w_{2n+3}(\theta_0)\neq0$, Theorem~\ref{thm:bifurcation-1} applies directly.

    Suppose now that $w_{2n+3}(\theta_0)=0$. The analytic submersion theorem provides an analytic curve $\theta_{\varepsilon}$ through $\theta_0$ at $\varepsilon=0$ with $\mathcal W_{n+1}(\theta_{\varepsilon})=(0,\ldots,0,\varepsilon)$. The rank remains $n+1$ for sufficiently small $\varepsilon$. For each such $\varepsilon\neq0$, the same application of \cite[Theorem E]{Novaes-Silva-21-zbMATH07391531} gives parameters arbitrarily close to $\theta_{\varepsilon}$ with $n$ hyperbolic limit cycles arbitrarily close to $p$. Letting $\varepsilon\to0$ and choosing these parameters and cycles successively closer to $\theta_{\varepsilon}$ and $p$, respectively, proves that the cyclicity at $\theta_0$ is at least $n$.
\end{proof}

Corollary~\ref{cor:bifurcation-2} is the analogue, for fold--fold singularities, of Christopher's criterion \cite{Christopher-05-zbMATH05035724}: if the linear parts of the first $n+1$ focus quantities at a center are independent, then $n$ crossing limit cycles bifurcate from it.
\begin{corollary}\label{cor:bifurcation-3}
Let $I\times U\subset\R\times\R^n$ be a domain, and let $Z_{a,\theta}=(Z_{a,\theta}^+,Z_{a,\theta}^-)$ be an analytic family of Filippov vector fields with a fold--fold singularity at the same point $p\in\Sigma$ for every $(a,\theta)\in I\times U$. Suppose that there exists $(a_0,\theta_0)\in I\times U$ such that $w_{2i+1}(a,\theta_0)=0$ for $1\le i\le n$ and every $a\in I$. Set
\[
\begin{aligned}
\Delta_1(a)&=\det\Jac_\theta(\mathcal W_{n-1},w_{2n+1})(a,\theta_0)=\det\Jac_\theta(\mathcal W_{n})(a,\theta_0),\\
\Delta_2(a)&=\det\Jac_\theta(\mathcal W_{n-1},w_{2n+3})(a,\theta_0).
\end{aligned}
\]
If $\Delta_1(a_0)=0$, $\Delta_1'(a_0)\neq0$, and $\Delta_2(a_0)\neq0$, then the cyclicity of $p$ at $(a_0,\theta_0)$ is at least $n$.
\end{corollary}

\begin{proof}
After translating the parameters, we may assume that $a_0=0$ and $\theta_0=0$. Since $\Delta_1$ has a simple zero at $0$, it is nonzero for all sufficiently small $a\neq0$. If $w_{2n+3}(a,0)\neq0$ for values of $a$ arbitrarily close to $0$, we can apply Theorem \ref{thm:bifurcation-1} at the corresponding points $(a,0)$. Letting these points tend to $(0,0)$ gives the desired lower bound on the cyclicity. We may therefore assume that $w_{2n+3}(a,0)=0$ for every $a$ near $0$.

We first observe that, on the slice $\Pi_a=\{a\}\times U$, we have at $(a,0)$
\[
\begin{aligned}
dw_3\wedge\cdots\wedge dw_{2n-1}\wedge dw_{2n+1}
&=\Delta_1(a)\,d\theta_1\wedge\cdots\wedge d\theta_n,\\
dw_3\wedge\cdots\wedge dw_{2n-1}\wedge dw_{2n+3}
&=\Delta_2(a)\,d\theta_1\wedge\cdots\wedge d\theta_n.
\end{aligned}
\]
Since $\Delta_2(0)\neq0$, the map $(\mathcal W_{n-1},w_{2n+3})$ is a submersion at $(0,0)$. Its zero fiber defines a germ of a smooth curve $C$. Similarly, $S=\{\mathcal W_{n-1}=0\}$ defines a germ of a smooth surface containing $C$. By the implicit function theorem, for each $a$ near $0$ there is a unique $\theta$ near $0$ such that $(a,\theta)\in C$. Since $(a,0)\in C$, we conclude that $C=\{(a,0)\}$ as germs at $(0,0)$.

Consider now the restriction of $w_{2n+1}$ to $S$. It vanishes on $C$, and $w_{2n+3}|_S$ is a smooth function defining $C$ in $S$. By the analytic version of Hadamard's lemma, there exists an analytic function $f$ on $S$ near $(0,0)$ such that
\[
w_{2n+1}|_S=f\,w_{2n+3}|_S.
\]
Differentiating on $S$ and evaluating at $(a,0)\in C$, we obtain
\[
d(w_{2n+1}|_S)_{(a,0)}
=f(a,0)\,d(w_{2n+3}|_S)_{(a,0)}.
\]
Thus $dw_{2n+1}-f(a,0)\,dw_{2n+3}$ annihilates $T_{(a,0)}S=\ker d\mathcal W_{n-1}(a,0)$ and hence lies in the span of $dw_3,\ldots,dw_{2n-1}$ at $(a,0)$. Taking the wedge product with $dw_3\wedge\cdots\wedge dw_{2n-1}$ and restricting to $\Pi_a$, we obtain
\[
\Delta_1(a)=f(a,0)\,\Delta_2(a).
\]

Since $\Delta_1(0)=0$, $\Delta_1'(0)\neq0$, and $\Delta_2(0)\neq0$, the restriction of $f$ to $C$ has a simple zero at $(0,0)$. Hence $C'=\{f=0\}\subset S$ is a smooth curve through $(0,0)$ that is transverse to $C$. At every point $q\in C'\setminus C$ sufficiently close to $(0,0)$, we have
\[
\mathcal W_{n-1}(q)=0,\qquad w_{2n+1}(q)=0,\qquad w_{2n+3}(q)\neq0.
\]
Moreover, $d(w_{2n+1}|_S)_q=w_{2n+3}(q)\,df_q\neq0$. Since $T_qS=\ker d\mathcal W_{n-1}(q)$, the Jacobian of $(\mathcal W_{n-1},w_{2n+1})$ with respect to $(a,\theta)$ has rank $n$ at $q$. Applying Theorem \ref{thm:bifurcation-1} at these points and letting them tend to $(0,0)$ proves the corollary.
\end{proof}

Corollary~\ref{cor:bifurcation-3} is the analogue, for fold--fold singularities, of
a criterion for one-parameter families of smooth centers, developed in
\cite{Gine-Gouveia-Torregrosa-21-zbMATH07291340,Gouveia-Torregrosa-21-zbMATH07283589}
(see also \cite[Proposition~2.1]{Torregrosa-25-zbMATH07971647}). The proof above does not
require a preliminary normalization of the linear parts of the focus quantities.
The corollary applies when $\Delta_1$ vanishes at $a_0$, so that Theorem~\ref{thm:bifurcation-1} cannot be applied directly at $(a_0,\theta_0)$: at $a_0$, the $n$-th focus quantity degenerates in the $\theta$-directions, and the extra direction $a$, along which $p$ remains a center or a weak focus of order at least $n+1$, recovers the missing rank.

\begin{remark}\label{rem:center-variety}
The points $q$ constructed in the proof of Corollary~\ref{cor:bifurcation-3} satisfy $w_3(q)=\cdots=w_{2n+1}(q)=0$ and $w_{2n+3}(q)\neq0$. Hence, in every family satisfying the hypotheses of Corollary~\ref{cor:bifurcation-3}, the set of parameters for which $p$ is a center is strictly contained in the zero set of $w_3,\ldots,w_{2n+1}$. For instance, Proposition~\ref{prop:15-limit-cycles} shows that, for piecewise quadratic fold--fold singularities, the center variety is not defined by $w_3,\ldots,w_{29}$.
\end{remark}

\begin{remark}[Pseudo-Hopf bifurcation]\label{rem:pseudo-hopf}
The cycles given by Theorem~\ref{thm:bifurcation-1} and Corollaries~\ref{cor:bifurcation-2} and~\ref{cor:bifurcation-3} bifurcate within families that preserve the fold--fold singularity. One further crossing limit cycle can be obtained by splitting the singularity, through the \emph{pseudo-Hopf bifurcation}. This phenomenon has been known since Filippov \cite[p.~241, item~b]{Filippov1988}. We use the precise statement, with proof, given by Novaes and Silva: \cite[Proposition~1]{Novaes-Silva-25-zbMATH07971545} treats fold--fold singularities with $V_2\neq0$, and \cite[Proposition~4]{Novaes-Silva-25-zbMATH07971545} proves the more general case of $(2k^+,2k^-)$-monodromic tangential singularities whose first nonvanishing Lyapunov coefficient is $V_{2\ell}$; fold--fold singularities correspond to $k^+=k^-=1$. In terms of the focus quantities, it reads as follows.

Let $p=(0,0)$ be a fold--fold singularity of $Z=(Z^+,Z^-)$ with $w_3=\cdots=w_{2\ell-1}=0$ and $w_{2\ell+1}\neq0$. By Proposition~\ref{prop:generate-the-same-ideal}, $V_2=\cdots=V_{2\ell-2}=0$ and $\delta V_{2\ell}=v_{2\ell}=-w_{2\ell+1}$. Consider the family
\[
Z_b(x,y)=
\begin{cases}
Z^+(x-b,y), & y>0,\\
Z^-(x,y), & y<0.
\end{cases}
\]
By \cite[Proposition~4]{Novaes-Silva-25-zbMATH07971545}, for every neighborhood $D$ of $p$ there is $b_0>0$ such that, for $0<|b|<b_0$ with $\operatorname{sign}(b)=\operatorname{sign}(w_{2\ell+1})$, the field $Z_b$ has a hyperbolic crossing limit cycle in $D$ surrounding a sliding segment. If $Z^+$ is polynomial, $Z^+(x-b,y)$ is polynomial of the same degree.

Now suppose that $Z$ has $n$ hyperbolic crossing limit cycles contained in $D\setminus\{p\}$ and that $p$ is not a center of $Z$. Being hyperbolic, these $n$ cycles persist for $|b|$ small and stay at a positive distance from $p$, whereas the new cycle can be taken in an arbitrarily small neighborhood of $p$. Hence $Z_b$ has $n+1$ crossing limit cycles in $D$.

This applies to the cycles given by Theorem~\ref{thm:bifurcation-1}, and hence by Corollaries~\ref{cor:bifurcation-2} and~\ref{cor:bifurcation-3}, whose proofs reduce to it. Indeed, the rank hypothesis of Theorem~\ref{thm:bifurcation-1} gives $dw_3(\theta_0)\neq0$, so the analytic function $w_3$ does not vanish identically on the open set $U_0$, and we may choose $\theta\in U_0$ with $w_3(\theta)\neq0$. For such $\theta$, $\ell=1$, and \cite[Proposition~1]{Novaes-Silva-25-zbMATH07971545} suffices. Consequently, each lower bound $n$ for the cyclicity obtained from these results within a class of polynomial Filippov vector fields of degree $m$ preserving the fold--fold singularity gives $n+1$ crossing limit cycles for polynomial perturbations of degree $m$.
\end{remark}

\subsection{Algorithms}\label{subsec:algorithms}

We describe an algorithm that proves, using Corollary~\ref{cor:bifurcation-2} or~\ref{cor:bifurcation-3}, that the cyclicity of a fold--fold singularity of a Filippov vector field is at least $n$. For a related computation, using Lyapunov coefficients, see \cite[Appendix A]{Novaes-Silva-21-zbMATH07391531}. 

\subsubsection*{Setting up the family of vector fields}

We start by specifying the components 
\[
    Z^{\pm} = \big(\sum a_{ij}^{\pm}x^iy^j\big)\partial_x + \big(\sum b_{ij}^{\pm}x^iy^j\big)\partial_y
\]
of a Filippov vector field with a fold--fold singularity at the origin. We assume that the singularity has already been shown to be a center or a weak focus of order at least $n+1$.

To apply Corollary \ref{cor:bifurcation-3}, we additionally suppose that $Z^{\pm}$ is the value at $a_0$ of a family of vector fields $Z^{\pm}_{a}$ with coefficients rational in $a$, for which $w_3,\ldots,w_{2n+1}$ vanish for all $a$ near $a_0$.

We introduce the perturbation parameters $\theta=(\theta_1,\ldots,\theta_d)$. We take $d\ge n+1$ for Corollary~\ref{cor:bifurcation-2} and $d=n$ for Corollary~\ref{cor:bifurcation-3}, where $a$ is an additional parameter. If more than $n$ perturbation directions are available for Corollary~\ref{cor:bifurcation-3}, we choose $n$ of them and use the same directions for both $\Delta_1$ and $\Delta_2$. Since the Jacobian we want to calculate depends only on the first jets of the coefficients, it suffices to use linear perturbations.

For each $\theta_k$, we choose a distinct coefficient from $a_{ij}^{\pm}$ and $b_{ij}^{\pm}$, excluding $a_{00}^{\pm}$, $b_{00}^{\pm}$ and $b_{10}^{\pm}$. For example, if $\theta_k$ is assigned to $a_{ij}^+$, we set $a_{ij}^+(\theta)=a_{ij}^+ + \theta_k$. We define the other perturbed coefficients in the same way and keep the remaining coefficients fixed. At the end of this step, we have defined a family of Filippov vector fields
\[
Z^{\pm}(\theta) =\left( \sum_{i,j\ge 0} a_{ij}^{\pm}(\theta)x^iy^j \right)\partial_x + \left( \sum_{i,j\ge 0} b_{ij}^{\pm}(\theta)x^iy^j \right)\partial_y
\]
with $\theta=0$ corresponding to the Filippov vector field whose cyclicity we want to bound from below. For Corollary~\ref{cor:bifurcation-3}, we use the same perturbations for each $a$, so that $Z^\pm(a,0)=Z_a^\pm$.

\begin{remark}
    For the vector fields we have in mind, these perturbations were sufficient to obtain the desired lower bound for the cyclicity. The conditions in \eqref{eq:contact-multiplicity-2} and \eqref{eq:invisible} involve only the fixed coefficients, so the family preserves the fold--fold singularity at the origin.
\end{remark}

\subsubsection*{Computations}

We compute the reduced formal first integrals of the two components of $Z_{\theta}$ separately. On each side, we start with $h_{00}^{\pm}=0$, $h_{10}^{\pm}=0$, $h_{20}^{\pm}=1$, and $h_{01}^{\pm}=-2a_{00}^{\pm}/b_{10}^{\pm}$. We use the normalization $h_{2r,0}^{\pm}=0$ for $r\ge2$ and the convention $h_{-1,s}^{\pm}=0$. We compute the remaining coefficients $h_{ij}^{\pm}$ in increasing order of the weight $i+2j$, from $3$ to $2n+3$, using the recurrence described in the proof of Lemma~\ref{lem:first-integral-is-polynomial}. Note that, to compute $\Jac_{\theta}(w_3,w_5,\ldots,w_{2n+3})(0)$ we need only the first jets at $0$ of the coefficients $h_{ij}^{\pm}$ with respect to $\theta$. Thus we take the first jet of \eqref{eq:recurrence}, producing the equation
\begin{multline}\label{eq:jet-normalized-first-integral}
    (r+1)a_{00}^{\pm}\,j^1(h_{r+1,s}^{\pm})+(s+1)b_{10}^{\pm}\,j^1(h_{r-1,s+1}^{\pm})\\
    =-\sum_{\substack{0\leq i\leq r,\;0\leq j\leq s\\ (i,j)\neq(0,0)}}
        (r-i+1)\,j^1(a_{ij}^{\pm})\,j^1(h_{r-i+1,s-j}^{\pm})\\
    -\sum_{\substack{0\leq i\leq r,\;0\leq j\leq s\\ (i,j)\neq(1,0)}}
        (s-j+1)\,j^1(b_{ij}^{\pm})\,j^1(h_{r-i,s-j+1}^{\pm}).
\end{multline}
Products of first jets are truncated after degree one in $\theta$. For Corollary~\ref{cor:bifurcation-3}, we keep $a$ symbolic throughout this computation. This is the recurrence of Lemma~\ref{lem:first-integral-is-polynomial} with coefficients in the ring of first jets, and it determines all the coefficients.

From \eqref{eq:focus-quantities}, we obtain
\[
j^1(w_i)=j^1(h_{i,0}^+)-j^1(h_{i,0}^-).
\]
If we want to apply Corollary \ref{cor:bifurcation-2}, we compute
\[
J=\Jac_{\theta}(w_3,w_5,\ldots,w_{2n+3})(0)
 =\Jac_{\theta}(j^1(w_3),j^1(w_5),\ldots,j^1(w_{2n+3}))(0).
\]
This is an $(n+1)\times d$ matrix. If we want to apply Corollary \ref{cor:bifurcation-3} instead, we compute the same Jacobian at $(a,0)$, keeping $a$ symbolic. Its first $n$ rows give
\[
J_1(a)=\Jac_{\theta}(w_3,\ldots,w_{2n-1},w_{2n+1})(a,0).
\]
Replacing the last row of $J_1(a)$ by the row for $w_{2n+3}$ gives
\[
J_2(a)=\Jac_{\theta}(w_3,\ldots,w_{2n-1},w_{2n+3})(a,0).
\]
These are $n\times n$ matrices, with $\Delta_1(a)=\det J_1(a)$ and $\Delta_2(a)=\det J_2(a)$. Write $\Delta_1=N/D$ in reduced form and choose a real root $a_0$ of $N$ in the parameter domain such that $N'(a_0)\ne0$ (then $D(a_0)\neq0$, since $N$ and $D$ are coprime). This gives $\Delta_1(a_0)=0$ and $\Delta_1'(a_0)=N'(a_0)/D(a_0)\ne0$. If $a_0$ is already specified by its minimal polynomial and an isolating interval, we can check that it is a root of $N$ by testing divisibility by its minimal polynomial. In this case, the condition $N'(a_0)\neq0$ can also be checked exactly: since the minimal polynomial $P_1$ of $a_0$ is separable, $N'(a_0)\neq0$ if and only if $P_1^2$ does not divide $N$.

The last step is to compute the rank of $J$ for Corollary~\ref{cor:bifurcation-2} or of $J_2(a_0)$ for Corollary~\ref{cor:bifurcation-3}. In the first case we need $\rk J=n+1$, with $w_3,\ldots,w_{2n+1}$ vanishing at the base point. In the second case we need $\rk J_2(a_0)=n$, which gives $\Delta_2(a_0)\ne0$. Together with the vanishing of $w_3,\ldots,w_{2n+1}$ along the family and the conditions on $\Delta_1$ checked above, this verifies the hypotheses of the corollary. In either case, we have proved that the cyclicity of $Z$ at the origin is at least $n$.

\subsubsection*{Optional step: reduction modulo a prime $\varpi$}

This step is used only in Proposition~\ref{prop:51-limit-cycles}. If we want to perform exact computations throughout, the algorithm is as described above. If the coefficients $a_{ij}^{\pm}, b_{ij}^{\pm}$ are algebraic numbers (for instance, rational numbers), it is possible to use reduction to a finite field $\mathbb{F}_\pr$ to simplify the rank computation. For this computation, we make the substitution described below before computing the coefficients $h_{ij}$ and reduce the resulting Jacobian modulo $\pr$ at the end. See \cite{graf-zbMATH05242832,graf-kroker-10-zbMATH05826167} for a similar approach in the case of the classical center-focus problem.

The idea behind this step is the following. Let $\alpha_1,\ldots,\alpha_k$ be algebraic numbers with primitive minimal polynomials $P_1,\ldots,P_k\in\mathbb{Z}[t]$, respectively. To simplify the analysis, suppose that $[\mathbb Q(\alpha_1,\ldots,\alpha_k):\mathbb Q]=\prod_{i=1}^k\deg P_i$, that is, the monomials $\alpha_1^{e_1}\cdots\alpha_k^{e_k}$ with $0\le e_i<\deg P_i$ form a $\mathbb{Q}$-basis of $\mathbb{Q}(\alpha_1,\ldots,\alpha_k)$. If $P(\alpha_1,\ldots,\alpha_k)=0$ for a polynomial expression $P$ with coefficients in $\mathbb{Q}$, we see by induction on $k$ that $P$ belongs to the ideal in $\mathbb{Q}[t_1,\ldots,t_k]$ generated by $P_1,\ldots,P_k$. If, in addition, $\pr$ divides neither the leading coefficients of the $P_i$ nor the denominators of the coefficients of $P$, the same holds in $\mathbb{F}_\pr$. Indeed, dividing successively by $P_k,\ldots,P_1$, each univariate in its own variable, introduces as new denominators only powers of their leading coefficients, and the remainder vanishes, since it has degree less than $\deg P_i$ in each $t_i$ and vanishes at $(\alpha_1,\ldots,\alpha_k)$. Hence $P=\sum_{i=1}^k G_iP_i$ with $G_i$ having coefficients whose denominators are prime to $\pr$. Thus $P(l_1,\ldots,l_k)\equiv 0 \pmod{\pr}$. Equivalently,
\begin{equation}\label{eq:mod-p-criterion}
	P(l_1,\ldots,l_k)\not\equiv0\pmod{\pr} \quad\Longrightarrow\quad P(\alpha_1,\ldots,\alpha_k)\neq0.
\end{equation}
This criterion justifies the algorithm.

Returning to the Filippov vector field, we express the coefficients $a_{ij}^{\pm},b_{ij}^{\pm}$ as rational expressions with rational coefficients in $\alpha_1,\ldots,\alpha_k$, with $\alpha_1,\ldots,\alpha_k$ as above. For Corollary~\ref{cor:bifurcation-3}, we take $\alpha_1=a_0$, so that, in step~\ref{reduction-mod-p-2}, we choose an integer $l_1$ to replace $a_0$. We proceed as follows.
\begin{enumerate}[label=\textup{(\roman*)}]
  \item\label{reduction-mod-p-1} Choose a prime $\pr>2n+3$ that does not divide any of the leading coefficients of $P_1,\ldots,P_k$ and such that each $P_i$ has a root modulo $\pr$. There are infinitely many such primes by \cite[Theorem 4 and Section 7]{nagell-zbMATH03287827}.
  \item\label{reduction-mod-p-2} For each $1\le i \le k$, choose an integer $l_i$ such that $P_i(l_i)\equiv 0\pmod{\pr}$.
  \item\label{reduction-mod-p-3} Replace each $\alpha_i$ by $l_i$ in the expressions for $a_{ij}^{\pm},b_{ij}^{\pm}$, defining $\hat{a}_{ij}^{\pm},\hat{b}_{ij}^{\pm}$. Check that the rational coefficients have denominators prime to $\pr$, that the denominators of the expressions remain nonzero modulo $\pr$ after substitution, and that $\hat{a}_{00}^{\pm}$ and $\hat{b}_{10}^{\pm}$ are nonzero modulo $\pr$.
\end{enumerate}
The recurrence described in \eqref{eq:jet-normalized-first-integral} divides only by $a_{00}^{\pm}$, $b_{10}^{\pm}$, and positive integers at most $2n+3$. Steps~\ref{reduction-mod-p-1} and~\ref{reduction-mod-p-3} ensure that these divisors remain invertible modulo $\pr$ after substitution. We carry out the recurrence over $\mathbb Q$ with the substituted coefficients and reduce the resulting Jacobian modulo $\pr$. Let $J_\ast$ denote the matrix being tested, namely $J$ for Corollary~\ref{cor:bifurcation-2} and $J_2(a_0)$ for Corollary~\ref{cor:bifurcation-3}, and let $m$ be its number of rows. If an $m\times m$ minor has nonzero reduction in $\mathbb{F}_\pr$, then by \eqref{eq:mod-p-criterion}, applied after clearing the invertible denominators, the corresponding original minor is also nonzero. Writing $\hat J$ for the reduced matrix, we have
\[
\rk \hat J=m \quad\Longrightarrow\quad \rk J_\ast=m.
\]
For Corollary~\ref{cor:bifurcation-3}, a nonzero reduction of $\Delta_1'(a_0)$ likewise proves that $\Delta_1'(a_0)\neq0$, provided the denominators in the expression used are invertible modulo $\pr$. The equality $\Delta_1(a_0)=0$ is checked in characteristic zero.

The following table summarizes which conditions are verified exactly and which ones modulo~$\varpi$.
\begin{center}
\begin{tabular}{@{}lll@{}}
\toprule
Condition & Corollary & Verification\\
\midrule
$w_3=\cdots=w_{2n+1}=0$ & \ref{cor:bifurcation-2}, \ref{cor:bifurcation-3} & exact\\
$\Delta_1(a_0)=0$ & \ref{cor:bifurcation-3} & exact\\
$\Delta_1'(a_0)\neq0$ & \ref{cor:bifurcation-3} & exact, or modulo $\varpi$\\
$\rk J=n+1$, resp.\ $\rk J_2(a_0)=n$ & \ref{cor:bifurcation-2}, resp.\ \ref{cor:bifurcation-3} & modulo $\varpi$\\
\bottomrule
\end{tabular}
\end{center}

\begin{remark}
If $\hat J$ has rank smaller than $m$, the test is inconclusive. All $m\times m$ minors of $J_\ast$ may vanish in characteristic zero, or they may all have zero reduction for the chosen prime. If at least one of these minors is nonzero in characteristic zero, only finitely many admissible primes can give this result. In this case, another admissible prime can be tried.
\end{remark}

\subsubsection*{Implementation of the focus quantities}

We reproduce, in Mathematica syntax, the code that computes the focus quantities, or their first jets, by the recurrence above; the hypotheses on $Z$ are assumed to have been checked beforehand. The following must be defined:
\begin{itemize}
  \item \texttt{nw}, the number of focus quantities to be computed, namely $w_3,w_5,\ldots,w_{2\,\texttt{nw}+1}$; for Corollary~\ref{cor:bifurcation-2}, $\texttt{nw}=n+1$;
  \item \texttt{degree}, the degree of $Z$;
  \item \texttt{jets}, equal to \texttt{True} to compute the first jets of the focus quantities with respect to the perturbation parameters at $0$, and to \texttt{False} to compute them exactly;
  \item \texttt{X0p}, \texttt{Y0p}, \texttt{X0n}, \texttt{Y0n}, the components $X^+$, $Y^+$, $X^-$, $Y^-$ of the unperturbed field, as polynomials in \texttt{x} and \texttt{y}, whose coefficients may depend on further symbolic parameters, such as $a$ in Corollary~\ref{cor:bifurcation-3};
  \item \texttt{PXp}, \texttt{PYp}, \texttt{PXn}, \texttt{PYn}, the perturbations of these components, linear in the perturbation parameters and not changing $a^\pm_{00}$, $b^\pm_{00}$ and $b^\pm_{10}$.
\end{itemize}
Listing~\ref{lst:setup} defines the perturbed field, the list \texttt{V} of perturbation parameters, the product \texttt{T} used in the recurrence and the coefficients \texttt{ap[i,j]}, \texttt{bp[i,j]}, \texttt{an[i,j]}, \texttt{bn[i,j]}, that is, $a^+_{ij}$, $b^+_{ij}$, $a^-_{ij}$, $b^-_{ij}$. When \texttt{jets} is \texttt{True}, \texttt{T} is the product of two first jets truncated after degree one in the parameters. The operator \texttt{T} can be adapted to compute higher-order jets. This is also the step where the optional reduction modulo a prime $\pr$ is applied, to simplify the computations: the substitution of each $\alpha_i$ by $l_i$ of step~\ref{reduction-mod-p-3} is made in \texttt{Xp}, \texttt{Yp}, \texttt{Xn}, \texttt{Yn}, before the coefficients are extracted. The recurrence is then carried out with the substituted coefficients, and only the resulting Jacobian is reduced modulo $\pr$.
\begin{lstlisting}[caption={Mathematica code for defining the perturbed field and the coefficients $a^\pm_{ij}$, $b^\pm_{ij}$.},label=lst:setup]
Xp = X0p + PXp; Yp = Y0p + PYp;
Xn = X0n + PXn; Yn = Y0n + PYn;
V = Complement[Variables[{PXp, PYp, PXn, PYn}], {x, y}];
V0 = Table[V[[i]] -> 0, {i, 1, Length[V]}];
If[jets,
  T[f_, g_] := (f /. V0) g + (g /. V0) f - (f /. V0) (g /. V0),
  T[f_, g_] := f g];
Do[ap[i, j] = Coefficient[Coefficient[Xp, x, i], y, j],
  {i, 0, degree}, {j, 0, degree}];
Do[bp[i, j] = Coefficient[Coefficient[Yp, x, i], y, j],
  {i, 0, degree}, {j, 0, degree}];
Do[an[i, j] = Coefficient[Coefficient[Xn, x, i], y, j],
  {i, 0, degree}, {j, 0, degree}];
Do[bn[i, j] = Coefficient[Coefficient[Yn, x, i], y, j],
  {i, 0, degree}, {j, 0, degree}];
\end{lstlisting}
The coefficients \texttt{hp[m,n]} $=h^+_{mn}$ are then computed by Listing~\ref{lst:recurrence}, one weight $d=m+2n$ at a time, as in the proof of Lemma~\ref{lem:first-integral-is-polynomial}. For even $d$, the equation \eqref{eq:recurrence} for the coefficient of $x^{m+1}y^{n-1}$ gives $h^+_{mn}$, for $n=1,\ldots,d/2$ and $m=d-2n$, starting from $h^+_{d,0}=0$; for odd $d$, the equation for the coefficient of $x^{m-1}y^{n}$ gives $h^+_{mn}$, for $m=1,3,\ldots,d$ and $n=(d-m)/2$.
\begin{lstlisting}[caption={Mathematica code for computing $h^+_{mn}$.},label=lst:recurrence]
hp[0, 0] = 0; hp[1, 0] = 0; hp[2, 0] = 1;
hp[0, 1] = -2 ap[0, 0]/bp[1, 0]; hp[-1, _] = 0;
Do[
  If[EvenQ[d],
    hp[d, 0] = 0;
    Do[m = d - 2 n;
      hp[m, n] = Expand[-((m + 2) ap[0, 0] hp[m + 2, n - 1]
        + Sum[If[{i, j} != {0, 0},
                 T[(m - i + 2) ap[i, j], hp[m - i + 2, n - j - 1]], 0]
            + If[{i, j} != {1, 0},
                 T[(n - j) bp[i, j], hp[m - i + 1, n - j]], 0],
            {i, 0, Min[m + 1, degree]},
            {j, 0, Min[n - 1, degree - i]}])/(n bp[1, 0])],
      {n, 1, d/2}],
    Do[n = (d - m)/2;
      hp[m, n] = Expand[-((n + 1) bp[1, 0] hp[m - 2, n + 1]
        + Sum[If[{i, j} != {0, 0},
                 T[(m - i) ap[i, j], hp[m - i, n - j]], 0]
            + If[{i, j} != {1, 0},
                 T[(n - j + 1) bp[i, j], hp[m - i - 1, n - j + 1]], 0],
            {i, 0, Min[m - 1, degree]},
            {j, 0, Min[n, degree - i]}])/(m ap[0, 0])],
      {m, 1, d, 2}]],
  {d, 3, 2 nw + 1}];
\end{lstlisting}
The coefficients \texttt{hn[m,n]} $=h^-_{mn}$ are computed by the same code, with \texttt{hp}, \texttt{ap} and \texttt{bp} replaced by \texttt{hn}, \texttt{an} and \texttt{bn}. Finally, the focus quantities \eqref{eq:focus-quantities} are computed by Listing~\ref{lst:focus}.
\begin{lstlisting}[caption={Mathematica code for computing the focus quantities $w_k$.},label=lst:focus]
Do[w[k] = hp[k, 0] - hn[k, 0], {k, 3, 2 nw + 1, 2}];
\end{lstlisting}
When \texttt{jets} is \texttt{True}, \texttt{w[k]} is the first jet $j^1(w_k)$, from which $J$, $J_1(a)$ and $J_2(a)$ are obtained by differentiation with respect to the parameters in \texttt{V}. A Mathematica notebook containing this code, with the vector field of Proposition~\ref{prop:31-limit-cycles} as a worked example, is publicly available at \cite{fazoli_2026_25575100}.

\subsection{New cyclicity bounds}\label{subsection:new-bounds}

We now apply the algorithm of Section~\ref{subsec:algorithms} to three explicit fold--fold centers, of degrees $2$, $3$ and $4$ (Propositions~\ref{prop:15-limit-cycles}, \ref{prop:31-limit-cycles} and~\ref{prop:51-limit-cycles}). Together they prove Theorem~\ref{thm:introduction-bounds}.

The supplementary material consists of three files, written in Mathematica syntax,
\begin{center}
\texttt{Proposition3\_Quadratic.txt},\quad \texttt{Proposition4\_Cubic.txt},\quad \texttt{Proposition5\_Quartic.txt}.
\end{center}
Each contains the vector field, the first integrals used in the proof of item~(a), and the first jets of the focus quantities: $w_3,\ldots,w_{31}$ for Proposition~\ref{prop:15-limit-cycles}, as polynomials in $a$ and linear forms in $\Lambda_1,\ldots,\Lambda_{16}$; $w_3,\ldots,w_{63}$ for Proposition~\ref{prop:31-limit-cycles}, with exact rational coefficients; and $w_3,\ldots,w_{103}$ for Proposition~\ref{prop:51-limit-cycles}, computed after the substitution $\sqrt2\mapsto l_1$, $\sqrt5\mapsto l_2$ and to be read modulo $\varpi=1000000009$. In the files, the perturbation parameters are denoted by \texttt{L[1]},\ldots,\texttt{L[16]} (that is, $\Lambda_1,\ldots,\Lambda_{16}$) for Proposition~\ref{prop:15-limit-cycles}, and by \texttt{Lxp[i,j]}, \texttt{Lyp[i,j]}, \texttt{Lxn[i,j]} and \texttt{Lyn[i,j]} for Propositions~\ref{prop:31-limit-cycles} and~\ref{prop:51-limit-cycles}, where the parameter is added to the coefficient of $x^iy^j$ in $X^+$, $Y^+$, $X^-$ and $Y^-$, respectively.

The three proofs follow the same steps.
\begin{enumerate}[label=\textup{(S\arabic*)}]
\item\label{step:fold-fold} \emph{Fold--fold singularity.} We check \eqref{eq:contact-multiplicity-2} and \eqref{eq:invisible} from the values of $X^\pm(0)$ and $\partial_xY^\pm(0)$.
\item\label{step:center} \emph{Center.} We give first integrals $H^\pm$ of $Z^\pm$, analytic near $p$ with $dH^\pm(p)\neq0$, whose restrictions $f^\pm(x)=H^\pm(x,0)$ to $\Sigma$ satisfy $f^+=\Psi\circ f^-$ for a germ of analytic diffeomorphism $\Psi$ at $f^-(0)$. Then $p$ is a center. Indeed, the function equal to $H^+$ on $\{y\geq0\}$ and to $\Psi\circ H^-$ on $\{y\leq0\}$ is continuous along $\Sigma$, and it is a first integral of $Z$ as in item~\ref{item:equiv-continuous-first-integral} of Theorem~\ref{thm:center-characterization}, since it is nonconstant: its restriction $f^+$ to $\Sigma$ is a fold (Section~\ref{subsec:reduced-first-integral}). Equivalently, $f^+$ and $f^-$ are folds associated with the same involution.
\item\label{step:perturbation} \emph{Perturbation and rank condition.} We add a parameter to each coefficient of $X^\pm$ and $Y^\pm$ of degree at most the degree of $Z$, except $a^\pm_{00}$, $b^\pm_{00}$ and $b^\pm_{10}$. Conditions \eqref{eq:contact-multiplicity-2} and \eqref{eq:invisible} involve only these three coefficients, so the origin remains a fold--fold singularity for every value of the parameters. Moreover, since $a^\pm_{00}$ and $b^\pm_{10}$ do not depend on the parameters, Lemma~\ref{lem:first-integral-is-polynomial} shows that every focus quantity is a polynomial in the parameters. Since the origin is a center of the unperturbed field, Theorem~\ref{thm:center-characterization} gives $w_{2i+1}=0$ there for every $i\geq1$. We then verify the rank condition of Corollary~\ref{cor:bifurcation-2} or~\ref{cor:bifurcation-3}.
\item\label{step:pseudo-hopf} \emph{Pseudo-Hopf bifurcation.} Remark~\ref{rem:pseudo-hopf} gives one more crossing limit cycle, by a perturbation of the same degree that splits the fold--fold singularity.
\end{enumerate}

\begin{proposition}\label{prop:15-limit-cycles}
Consider the one-parameter family of piecewise quadratic planar vector fields
\[
Z_a(x,y)=
\begin{cases}
Z_a^+(x,y), & y>0,\\[2pt]
Z_a^-(x,y), & y<0,
\end{cases}
\qquad
Z_a^{\pm}=\bigl(X_a^{\pm},\,Y_a^{\pm}\bigr),
\qquad a\in\mathbb{R},
\]
where, setting $\rho_1(a)=3a^2+3a-2$ and $\rho_2(a)=3a^2+6a-1$,
\begin{align*}
X_a^+ ={}& 1-\frac{(3a^2-14a-1)\,\rho_1(a)}{32}\,y
          -\frac{9a^3+13a^2-5a-1}{16}\,x^2\\
         &-\frac{\rho_1(a)\,(63a^3+67a^2-31a-3)}{128}\,xy
          -\frac{\rho_1(a)\,(9a^2+8a-5)(33a^3+33a^2-17a-1)}{1024}\,y^2,\\[1ex]
Y_a^+ ={}& -x-\frac{3a^2+20a-3}{8}\,y+a\,x^2
          +\frac{75a^3+63a^2-43a+1}{32}\,xy\\
         &+\frac{333a^5+585a^4-126a^3-326a^2+113a-3}{256}\,y^2,\\[1ex]
X_a^- ={}& -1-\frac{3(a-1)^2\,\rho_2(a)}{32}\,y
          -\frac{(a-1)^2(3a-1)}{16}\,x^2
          +\frac{3(a-1)^2(3a-1)\,\rho_2(a)}{64}\,xy\\
         &-\frac{3(a-1)^2(a+3)(3a-1)(5a-1)\,\rho_2(a)}{1024}\,y^2,\\[1ex]
Y_a^- ={}& -x+\frac{3a^2+18a-5}{8}\,y+\frac{3a-1}{4}\,x^2
          -\frac{(a+3)(3a-1)(5a-1)}{16}\,xy\\
         &+\frac{(3a-1)(33a^4+132a^3+158a^2-76a+9)}{256}\,y^2.
\end{align*}
Let $R_{31}$ be the polynomial of degree $31$ given by
\[
\begin{aligned}
R_{31}(a) ={}& -36913252005036\,a^{31}-1080477711547641\,a^{30}+2857308981871761\,a^{29}\\
 &-4896833107823658\,a^{28}-6658362136611036\,a^{27}+155614840593269202\,a^{26}\\
 &+724187074493609424\,a^{25}+1598151323574476298\,a^{24}\\
 &+2387144331739850640\,a^{23}+2715156273282616713\,a^{22}\\
 &+2498839160075411763\,a^{21}+1927863185200059354\,a^{20}\\
 &+1269683529405046992\,a^{19}+723137011768524360\,a^{18}+361543200127479894\,a^{17}\\
 &+160738870910851710\,a^{16}+63738457928990868\,a^{15}+22392339077485801\,a^{14}\\
 &+6903803546485079\,a^{13}+1853363991390266\,a^{12}+431217323656388\,a^{11}\\
 &+86950169240666\,a^{10}+15201428854244\,a^{9}+2266517451446\,a^{8}+270885906824\,a^{7}\\
 &+22064650151\,a^{6}+557400581\,a^{5}-118848106\,a^{4}-16130488\,a^{3}\\
 &-965012\,a^{2}-48426\,a-2238.
\end{aligned}
\]
Then the following statements hold:
\begin{enumerate}
\item[\textup{(a)}] For every $a\in\mathbb{R}$, the origin is a fold--fold center of $Z_a$.
\item[\textup{(b)}] The polynomial $R_{31}$ is irreducible over $\mathbb Q$ and has exactly seven real roots, all of them simple. If $a^*$ is one of these roots, then there exists a piecewise quadratic perturbation of $Z_{a^*}$ with $15$ crossing limit cycles bifurcating from the origin. Fourteen of them bifurcate from the fold--fold center under perturbations that preserve the fold--fold singularity \textup{(}Corollary~\textup{\ref{cor:bifurcation-3})}, and the remaining one comes from a pseudo-Hopf bifurcation.
\end{enumerate}
\end{proposition}

\begin{proof}
\emph{Step~\ref{step:fold-fold}.} For every $a$, we have $X_a^\pm(0)=\pm1$ and $\partial_xY_a^\pm(0)=-1$, so \eqref{eq:contact-multiplicity-2} and \eqref{eq:invisible} hold.

\emph{Step~\ref{step:center}.} Set $E(a)=27a^4-18a^2-24a-1$ and let $\mathcal E$ be the finite set formed by $0,\pm1,\pm\frac13$ and the real roots of $E$. We first assume that $a\notin\mathcal E$. Let $q=x+\rho_1(a)\,y/4$ and
\[
\begin{aligned}
F_1={}&1-\frac{(a+1)(3a-1)}{4}\,q,\\
F_2={}&1+\frac{(a-3)(3a-1)}{8}\,q-\frac{(a-1)(3a-1)^2}{32}\,q^2-\frac{(3a-1)^2(3a^2+1)}{64}\,y\\
&-\frac{(a-1)(a+1)(3a-1)^3}{256}\,qy,\\
F_3={}&E(a)\Bigl(1-\frac{3a-1}{2}\,q\Bigr)+\frac{(3a-1)^2(3a+1)(9a^4-12a^3+14a^2+4a+1)}{32}\,y\\
&+\frac{(a-1)(3a-1)^2(27a^3+39a^2+29a+1)}{16}\,q^2\\
&+\frac{(a-1)(a+1)(3a-1)^3(3a+1)(9a^2+2a+1)}{64}\,qy\\
&+\frac{a(a-1)^2(a+1)(3a-1)^3}{16}\,q^3+\frac{(a-1)^2(a+1)^2(3a-1)^4(3a+1)}{512}\,q^2y,
\end{aligned}
\]
\[
\begin{aligned}
G_1&=1-ax+\tfrac{a\rho_2(a)}{4}\,y, &
G_2&=1-\tfrac{a-1}{32}\bigl(8x+3(a-1)^2y\bigr),\\
G_3&=1-\tfrac{(a+1)(3a-1)}{16}\bigl(4x-\rho_2(a)\,y\bigr), &
G_4&=1+\tfrac{(a-1)(3a-1)}{64}\bigl(8x+3(a-1)^2y\bigr).
\end{aligned}
\]
A direct computation shows that
\[
H^+=\frac{F_1F_2^2}{F_3^2}\qquad\text{and}\qquad H^-=\frac{G_1G_2^2}{G_3G_4^2}
\]
are rational first integrals of $Z_a^+$ and $Z_a^-$, respectively. Since $F_1(0)=F_2(0)=G_i(0)=1$ and $F_3(0)=E(a)\neq0$, both are analytic near the origin. Moreover, $\partial_xH^\pm(0)=0$,
\[
\partial_yH^+(0)=-\frac{(a+1)^2(3a-1)^6}{32\,E(a)^3}\neq0
\quad\text{and}\quad
\partial_yH^-(0)=-\frac{(a-1)(3a+1)^3}{32}\neq0.
\]
Let
\[
\Phi(t)=-\frac{1}{64a(a-1)(3a+1)^3}\,\frac{1-2\kappa t}{(1-\kappa t)^2},\qquad \kappa=\frac{(a+1)(3a-1)^3}{32a}.
\]
A direct computation shows that the restrictions $f^\pm(x)=H^\pm(x,0)$ satisfy $f^+=\Phi\circ f^-$, as an identity between rational functions of $(a,x)$. Since $f^-(0)=1$, $1-\kappa=-E(a)/(32a)\neq0$, and
\[
\Phi'(1)=-\frac{(a+1)^2(3a-1)^6}{(a-1)(3a+1)^3E(a)^3}\neq0,
\]
the function $\Phi$ is a local analytic diffeomorphism at $f^-(0)$. By Step~\ref{step:center}, the origin is a center of $Z_a$ for every $a\notin\mathcal E$.

Finally, since $a^\pm_{00}=\pm1$ and $b^\pm_{10}=-1$ do not depend on $a$, Lemma~\ref{lem:first-integral-is-polynomial} shows that each focus quantity $w_{2i+1}(a)$ of $Z_a$ is a polynomial in $a$. By Theorem~\ref{thm:center-characterization}, it vanishes on the infinite set $\mathbb R\setminus\mathcal E$, hence identically. Theorem~\ref{thm:center-characterization} then shows that the origin is a center for every $a\in\mathbb R$. This proves~(a).
 
\emph{Step~\ref{step:perturbation}.} Consider the family $Z_{a,\Lambda}$, $(a,\Lambda)\in\mathbb R\times\mathbb R^{16}$, obtained from $Z_a$ by adding
\[
\begin{aligned}
&\Lambda_1y+\Lambda_2x^2+\Lambda_3xy+\Lambda_4y^2 \ \text{to } X_a^+, &&
\Lambda_5y+\Lambda_6x^2+\Lambda_7xy+\Lambda_8y^2 \ \text{to } Y_a^+,\\
&\Lambda_9y+\Lambda_{10}x^2+\Lambda_{11}xy+\Lambda_{12}y^2 \ \text{to } X_a^-, &&
\Lambda_{13}y+\Lambda_{14}x^2+\Lambda_{15}xy+\Lambda_{16}y^2 \ \text{to } Y_a^-.
\end{aligned}
\]
These are the perturbations of Step~\ref{step:perturbation}, except that the coefficients $a^\pm_{10}$ are not perturbed. Hence the origin is a fold--fold singularity of $Z_{a,\Lambda}$ for every $(a,\Lambda)$, and the focus quantities of $Z_{a,\Lambda}$ are polynomials in $(a,\Lambda)$. Let $\theta\in\mathbb R^{14}$ denote the parameters $\Lambda_k$ with $k\neq6,14$, and set $\Lambda_6=\Lambda_{14}=0$. We apply Corollary~\ref{cor:bifurcation-3} with $n=14$, $I=\mathbb R$, $U=\mathbb R^{14}$ and $\theta_0=0$. By~(a), $w_{2i+1}(a,0)=0$ for every $i\geq1$ and every $a\in\mathbb R$. An exact computation with the algorithm of Section~\ref{subsec:algorithms} gives
\[
\Delta_1(a)=C\,a^{34}(a+1)^{36}(a-1)^{42}(3a-1)^{55}(3a+1)^{57}\,R_{31}(a),\qquad C\in\mathbb Q\setminus\{0\},
\]
and shows that $\Delta_2$ is a polynomial of degree $259$ coprime with $R_{31}$. Moreover, $R_{31}$ is irreducible over $\mathbb Q$, since its reduction modulo $149$ has degree $31$ and is irreducible over $\mathbb F_{149}$. In particular, its roots are simple. By Sturm's theorem, exactly seven of them are real; one of them is approximately $0.08355$. Let $a^*$ be one of them. Then $\Delta_1(a^*)=0$. Since $R_{31}$ is squarefree and does not vanish at $0,\pm1,\pm\frac13$, we have $\Delta_1'(a^*)\neq0$. Since $\Delta_2$ is coprime with $R_{31}$, we have $\Delta_2(a^*)\neq0$. By Corollary~\ref{cor:bifurcation-3}, the cyclicity of the origin at $(a^*,0)$, within the family $Z_{a,\Lambda}$, is at least $14$.

Corollary~\ref{cor:bifurcation-2} alone gives only $13$ cycles in this family. Indeed, for every $a$ with $\Delta_1(a)\neq0$, the matrices $\Jac_\theta(w_3,\ldots,w_{2k+1})(a,0)$ have rank $k$ for $k\leq14$, and the rank is still $14$ for $k=15$. At the roots of $R_{31}$, the rank of $\Jac_\theta(w_3,\ldots,w_{29})(a,0)$ drops to $13$, and the direction $a$ recovers the missing rank, as described after Corollary~\ref{cor:bifurcation-3} (see also Remark~\ref{rem:center-variety}).

\emph{Step~\ref{step:pseudo-hopf}.} By Remark~\ref{rem:pseudo-hopf}, a translation $Z^+_{a,\Lambda}(x-b,y)$ of the upper field, which is again quadratic, produces a fifteenth crossing limit cycle. This proves~(b).
\end{proof}

\begin{proposition}\label{prop:31-limit-cycles}
Consider the piecewise cubic planar vector field
\[
Z(x,y)=
\begin{cases}
Z^+(x,y), & y>0,\\[2pt]
Z^-(x,y), & y<0,
\end{cases}
\qquad
Z^{\pm}=\bigl(X^{\pm},\,Y^{\pm}\bigr),
\]
where
\begin{align*}
X^+ &= 45x^{3} - 9x^{2}y + 126x^{2} - 18xy + 113x - 9y + 32,\\
Y^+ &= -27x^{3} + 36x^{2}y + 18xy^{2} + 9y^{3} - 45x^{2} + 108xy + 45y^{2} - 15x + 87y,
\end{align*}
and
\begin{align*}
X^- &= -49x^{3} + 2x^{2}y - xy^{2} - 149x^{2} + 6xy - y^{2} - 148x + 4y - 48,\\
Y^- &= -66x^{3} - 11x^{2}y + 28xy^{2} + y^{3} - 187x^{2} - 78xy + 25y^{2} - 132x - 76y.
\end{align*}
Then the following statements hold:
\begin{enumerate}
\item[\textup{(a)}] The origin is a fold--fold center of $Z$.
\item[\textup{(b)}] There exists a piecewise cubic perturbation of $Z$ with $31$ crossing limit cycles bifurcating from the origin. Thirty of them bifurcate from the fold--fold center under perturbations that preserve the fold--fold singularity \textup{(}Corollary~\textup{\ref{cor:bifurcation-2})}, and the remaining one comes from a pseudo-Hopf bifurcation.
\end{enumerate}
\end{proposition}

\begin{proof}
\emph{Step~\ref{step:fold-fold}.} Here $X^+(0)=32$, $X^-(0)=-48$, $\partial_xY^+(0)=-15$ and $\partial_xY^-(0)=-132$, so \eqref{eq:contact-multiplicity-2} and \eqref{eq:invisible} hold.

 \emph{Step~\ref{step:center}.} 
 Let
\[
\begin{aligned}
F_1&=9x^3+9x^2y+36x^2+18xy+42x+8y+14,\\
F_2&=3x^3+9x^2y+9xy^2+3y^3+18x^2+36xy+18y^2+24x+32y+8,\\
F_3&=x+1,\\
G_1&=9x^2+3xy+15x+3y+5,\\
G_2&=121x^2+22xy+y^2+220x+20y+88,\\
G_3&=x+1,\qquad G_4=y-x-2.
\end{aligned}
\]
A direct computation shows that
\[
H^+=\frac{F_1^3}{F_2F_3^6}\qquad\text{and}\qquad H^-=\frac{G_1^2}{G_2G_3^3G_4}
\]
are rational first integrals of $Z^+$ and $Z^-$, respectively. Since $F_2(0)=8$, $F_3(0)=G_3(0)=1$, $G_2(0)=88$ and $G_4(0)=-2$, both are analytic near the origin. Moreover, $\nabla H^+(0)=(0,-784)$ and $\nabla H^-(0)=(0,-405/1936)$.

The restrictions $f^\pm(x)=H^\pm(x,0)$ of $H^\pm$ to $\Sigma$ factor through the same function. Indeed, let
\[
g(x)=-\frac{(x+2)(11x^2+20x+8)}{8(x+1)^3}.
\]
Then
\[
f^\pm=\Psi^\pm\circ g,\qquad
\Psi^+(t)=\frac{(1+4t)^3}{1+t},\qquad
\Psi^-(t)=\frac{(8t+11)^2}{88t}.
\]
We have $g(0)=-2$, $(\Psi^+)'(-2)=-245$ and $(\Psi^-)'(-2)=135/352$, so $\Psi^\pm$ are local analytic diffeomorphisms at $-2$, and $f^+=\Psi\circ f^-$ with $\Psi=\Psi^+\circ(\Psi^-)^{-1}$. By Step~\ref{step:center}, the origin is a center. This proves~(a).

\emph{Step~\ref{step:perturbation}.} Let $Z_\theta$, $\theta\in\mathbb R^{d}$, be the family obtained by adding a parameter to each coefficient of $X^\pm,Y^\pm$ of degree at most $3$, except $a^\pm_{00}$, $b^\pm_{00}$ and $b^\pm_{10}$. Then $d=34$ and $Z_0=Z$. The coefficients of $Z$ are integers, so we compute in exact rational arithmetic. We obtain
\[
\rk\Jac_\theta(w_3,w_5,\ldots,w_{63})(0)=31.
\]
By~(a), $w_{2i+1}(0)=0$ for every $i\geq1$. Hence Corollary~\ref{cor:bifurcation-2} applies with $n=30\leq d-1$, and the cyclicity of the origin at $\theta=0$, within the family $Z_\theta$, is at least $30$.

\emph{Step~\ref{step:pseudo-hopf}.} By Remark~\ref{rem:pseudo-hopf}, a translation $Z^+_\theta(x-b,y)$ of the upper field, which is again cubic, produces a thirty-first crossing limit cycle. This proves~(b).
\end{proof}

\begin{proposition}\label{prop:51-limit-cycles}
Consider the piecewise quartic planar vector field
\[
Z(x,y)=
\begin{cases}
Z^+(x,y), & y>0,\\[2pt]
Z^-(x,y), & y<0,
\end{cases}
\qquad
Z^{\pm}=\bigl(X^{\pm},\,Y^{\pm}\bigr),
\]
where
\begin{align*}
X^+ ={}& 888x^{4} - 6644x^{3}y - 5868x^{2}y^{2} + 1026xy^{3} + 1980x^{3} - 17388x^{2}y - 15318xy^{2}\\
&\quad + 6102y^{3} - 6792x^{2} - 11253xy - 13806y^{2} - 18930x - 9265y - 10032\\
&+\sqrt2\,\bigl(628x^{4} - 4716x^{3}y - 3762x^{2}y^{2} - 162xy^{3} + 1388x^{3} - 12264x^{2}y - 6030xy^{2}\\
&\quad\, - 3888y^{3} - 5001x^{2} - 4668xy + 1530y^{2} - 14143x + 6987y - 7334\bigr),\\[1ex]
Y^+ ={}& {-}888x^{3}y - 12876x^{2}y^{2} + 492xy^{3} - 1026y^{4} - 60x^{2}y - 21648xy^{2} + 1830y^{3}\\
&\quad - 540xy - 19071y^{2} + 612x + 3882y\\
&+\sqrt2\,\bigl(-628x^{3}y - 9108x^{2}y^{2} + 402xy^{3} + 162y^{4} - 48x^{2}y - 15336xy^{2} + 4152y^{3}\\
&\quad\, - 495xy - 11124y^{2} + 414x + 3142y\bigr),
\end{align*}
and
\begin{align*}
X^- ={}& {-}223728583856x^{4} + 704541141832x^{3}y + 76296292270x^{2}y^{2} - 8774918488952xy^{3}\\
&\quad - 18530342468716y^{4} - 817512707704x^{3} + 2749222034944x^{2}y + 1052301236514xy^{2}\\
&\quad - 17169618683712y^{3} - 431398448272x^{2} + 2990845058960xy + 1510447483050y^{2}\\
&\quad + 1758374314488x + 656658220240y + 2047918191088\\
&+\sqrt5\,\bigl(100210528992x^{4} - 323841625976x^{3}y + 783042466866x^{2}y^{2} - 4308173511928xy^{3}\\
&\quad\, - 8214181109412y^{4} + 366919164392x^{3} - 1287688623056x^{2}y + 2967561426082xy^{2}\\
&\quad\, - 8440114456840y^{3} + 197079218512x^{2} - 1465658994976xy + 2868745568986y^{2}\\
&\quad\, - 780564811576x - 386722220368y - 912823246896\bigr),\\[1ex]
Y^- ={}& {-}476659330280x^{4} + 1463386012968x^{3}y - 1653486889934x^{2}y^{2} + 1129439086930xy^{3}\\
&\quad - 6951246293178y^{4} - 2237193707232x^{3} + 6507722914308x^{2}y - 5859182472682xy^{2}\\
&\quad + 2440150960423y^{3} - 3707763607328x^{2} + 9534991274380xy - 5592080146642y^{2}\\
&\quad - 2078974331808x + 4965188849632y\\
&+\sqrt5\,\bigl(213169127416x^{4} - 654004105832x^{3}y + 748987631502x^{2}y^{2} - 240049896482xy^{3}\\
&\quad\, - 2969980924614y^{4} + 1000506921040x^{3} - 2907676392324x^{2}y + 2658492142482xy^{2}\\
&\quad\, - 433323600985y^{3} + 1658168979808x^{2} - 4258858407804xy + 2534706303822y^{2}\\
&\quad\, + 929749816864x - 2216959982688y\bigr).
\end{align*}
Then the following statements hold:
\begin{enumerate}
\item[\textup{(a)}] The origin is a fold--fold center of $Z$.
\item[\textup{(b)}] There exists a piecewise quartic perturbation of $Z$ with $51$ crossing limit cycles bifurcating from the origin. Fifty of them bifurcate from the fold--fold center under perturbations that preserve the fold--fold singularity \textup{(}Corollary~\textup{\ref{cor:bifurcation-2})}, and the remaining one comes from a pseudo-Hopf bifurcation.
\end{enumerate}
\end{proposition}

\begin{proof}
\emph{Step~\ref{step:fold-fold}.} Here
\[
\begin{aligned}
X^+(0)&=-(10032+7334\sqrt2)\approx-2.04\cdot10^{4},\\
\partial_xY^+(0)&=612+414\sqrt2\approx1.20\cdot10^{3},\\
X^-(0)&=2047918191088-912823246896\sqrt5\approx6.78\cdot10^{9},\\
\partial_xY^-(0)&=-2078974331808+929749816864\sqrt5\approx9.46\cdot10^{6},
\end{aligned}
\]
so \eqref{eq:contact-multiplicity-2} and \eqref{eq:invisible} hold.

\emph{Step~\ref{step:center}.} 
A direct computation shows that
\[
H^+=\frac{F_1^2}{F_2^3F_3^4}\qquad\text{and}\qquad H^-=\frac{G_1^2}{G_2^3G_3^{10}}
\]
are rational first integrals of $Z^+$ and $Z^-$, respectively, where
\[
\begin{aligned}
F_2&=16xy+(80-48\sqrt2)\,y+12-3\sqrt2,\\
F_3&=4606(1+x)+(580+432\sqrt2)\,x^2+(672-1596\sqrt2)\,xy\\
&\quad-(34398-24696\sqrt2)\,y^2-(41748-26607\sqrt2)\,y,\\
G_2&=(162291371-72658927\sqrt5)(1+x)-(175340132-74055388\sqrt5)\,y\\
&\quad+(56451150-25265396\sqrt5)\,x^2-(83565724-35529164\sqrt5)\,xy+58619902\,y^2,\\
G_3&=19y-(17-7\sqrt5)(x+2),
\end{aligned}
\]
and $F_1$ and $G_1$ are polynomials of degrees $6$ and $7$ with coefficients in $\mathbb Q(\sqrt2)$ and $\mathbb Q(\sqrt5)$, respectively, given in the supplementary material. Since $F_2$, $F_3$, $G_2$ and $G_3$ do not vanish at the origin and $F_1(0)=G_1(0)=1$, $H^\pm$ are analytic near the origin, with $\partial_xH^\pm(0)=0$ and $\partial_yH^\pm(0)\neq0$. Moreover, their restrictions $f^\pm(x)=H^\pm(x,0)$ to $\Sigma$ satisfy
\[
f^\pm\circ\phi=f^\pm,\qquad \phi(x)=-\frac{x}{1+x}.
\]
Since $\phi\circ\phi=\mathrm{id}$, $\phi(0)=0$ and $\phi'(0)=-1$, $f^+$ and $f^-$ are folds associated with the same involution $\phi$, and the origin is a center by Step~\ref{step:center}. This proves~(a).

\emph{Step~\ref{step:perturbation}.} Let $Z_\theta$, $\theta\in\mathbb R^{d}$, be the family obtained by adding a parameter to each coefficient of $X^\pm,Y^\pm$ of degree at most $4$, except $a^\pm_{00}$, $b^\pm_{00}$ and $b^\pm_{10}$. Then $d=54$ and $Z_0=Z$. By~(a), $w_{2i+1}(0)=0$ for every $i\geq1$.

The vector field $Z$ and the family $Z_\theta$ have real coefficients, and the rank to be computed is that of the real Jacobian matrix $\Jac_\theta(w_3,\ldots,w_{103})(0)$, whose entries lie in $\mathbb Q(\sqrt2,\sqrt5)\subset\mathbb R$. Computing it in exact arithmetic is demanding, because the coefficients grow quickly. We therefore use, only as a computational device, the optional reduction modulo a prime of Section~\ref{subsec:algorithms}, with $\alpha_1=\sqrt2$, $\alpha_2=\sqrt5$, $P_1=t^2-2$ and $P_2=t^2-5$; the degree assumption made there holds, since $[\mathbb Q(\sqrt2,\sqrt5):\mathbb Q]=4$. We take the prime $\varpi=1000000009>103$ and the integers $l_1=291087696$ and $l_2=383008016$, which satisfy $l_1^2\equiv2$ and $l_2^2\equiv5\pmod{\varpi}$. The coefficients of $Z^\pm$ lie in $\mathbb Z[\sqrt2]$ and $\mathbb Z[\sqrt5]$, so no denominators appear, and after the substitution $\sqrt2\mapsto l_1$, $\sqrt5\mapsto l_2$ the coefficients $\hat a^\pm_{00}$ and $\hat b^\pm_{10}$ are nonzero modulo $\varpi$. Hence steps~\ref{reduction-mod-p-1}--\ref{reduction-mod-p-3} of Section~\ref{subsec:algorithms} are satisfied.

We then compute the first jets of $w_3,\ldots,w_{103}$ with the substituted coefficients. Their constant terms are nonzero rational numbers divisible by $\varpi$, as they must be, since $w_{2i+1}(0)=0$ in $\mathbb Q(\sqrt2,\sqrt5)$. The reduction modulo $\varpi$ of the Jacobian, a $51\times54$ matrix $\hat J$, has rank $51$ over $\mathbb F_\varpi$. Hence some $51\times51$ minor of $\hat J$ is nonzero, and, by \eqref{eq:mod-p-criterion}, so is the corresponding minor of the original Jacobian. Therefore
\[
\rk\Jac_\theta(w_3,w_5,\ldots,w_{103})(0)=51.
\]
Corollary~\ref{cor:bifurcation-2} applies with $n=50\leq d-1$, and the cyclicity of the origin at $\theta=0$, within the family $Z_\theta$, is at least $50$.

\emph{Step~\ref{step:pseudo-hopf}.} By Remark~\ref{rem:pseudo-hopf}, a translation $Z^+_\theta(x-b,y)$ of the upper field, which is again quartic, produces a fifty-first crossing limit cycle. This proves~(b).
\end{proof}

	\section*{Acknowledgments}
	
 GF was supported by the São Paulo Research Foundation (FAPESP), Grant No. 2026/14134-9.
 LFG was supported by the Conselho Nacional de Desenvolvimento Científico e Tecnológico (CNPq), Grant No. 307128/2026-1. DDN was supported by the São Paulo Research Foundation (FAPESP), Grant Nos. 2024/15612-6 and 2026/03312-3; by the Conselho Nacional de Desenvolvimento Científico e Tecnológico (CNPq), Grant No. 301878/2025-0; and by the Coordenação de Aperfeiçoamento de Pessoal de Nível Superior - Brasil (CAPES), through the MATH-AmSud program, Grant No. 88881.179491/2025-01. 

\bibliographystyle{abbrv}
	
\bibliography{references}

\end{document}